\documentclass[10pt, reqno]{amsart}
\usepackage[utf8]{inputenc}

\usepackage{style}
\usepackage{needspace}
\hypersetup{pdftitle={On random independent sets and colorings of triangle-free hypergraphs}}
\usepackage{dsfont}
\newcommand{\I}{\mathds{1}}

\newcommand{\hedge}[2]{%
  \path let \p1 = ($(#2)-(#1)$) in
    \pgfextra{\pgfmathsetmacro\hangle{atan2(\y1,\x1)}%
              \pgfmathsetmacro\hrad{veclen(\x1,\y1)/2 + 14.2264}
              \xdef\hangle{\hangle}\xdef\hrad{\hrad}};
  \coordinate (hmid) at ($(#1)!0.5!(#2)$);
  \draw[rotate around={\hangle:(hmid)}] (hmid) ellipse ({\hrad pt} and 0.25cm);}

\title[On random independent sets and colorings of triangle-free hypergraphs]{On random independent sets and colorings\\of triangle-free hypergraphs}

\author{Ayush Basu$^\star$}
\address{$^\star$Department of Mathematics, University of Illinois Urbana--Champaign}
\email{ayushb@illinois.edu}

\author{Abhishek Dhawan$^\star$}
\email{adhawan2@illinois.edu}
\thanks{Abhishek Dhawan is supported by NSF RTG grant DMS-1937241.}

\author{Lina Li$^\dagger$}
\address{$^\dagger$Department of Mathematics, University of Mississippi}
\email{lli5@olemiss.edu}
\thanks{Lina Li is supported by the Simons Foundation SFI-MPS-TSM-00024322.}

\author{Baiqing Liu$^\star$}
\email{baiqing2@illinois.edu}

\author{Ethan Luo$^\ddagger$}
\address{$^\ddagger$Department of Computer Science, University of Illinois Urbana--Champaign}
\email{ethanl11@illinois.edu}

\author{Abhishek Methuku$^\star$}
\email{methuku@illinois.edu}
\thanks{Abhishek Methuku is supported by a Simons award SFI-MPS-TSM-00025583 and the UIUC Campus Research Board Award RB25050.}

\author{Minh-Quan Vo$^\star$}
\email{vo15@illinois.edu}

\date{}

\begin{document}

\maketitle

\begin{abstract}
    A classical result of Ajtai, Koml\'os, and Szemer\'edi, sharpened by Shearer, states that every $n$-vertex triangle-free graph with average degree $d$ has an independent set of size $(1-o_d(1))\,n\log d/d$. For the corresponding counting problem, a line of work culminating in a recent result of Buys, van den Heuvel, and Kang shows that such a graph has at least $\exp\bigl((1-o_d(1))\,n(\log d)^2/(2d)\bigr)$ independent sets, which is sharp. For $k$-uniform hypergraphs with $k\ge 3$, Cooper, Dutta, and Mubayi determined the order of magnitude for linear hypergraphs, but the optimal constant remained unknown.

    We show that every $n$-vertex $k$-uniform triangle-free hypergraph with average degree at most $d$ has at least
    \[
        \exp\left((1-o_d(1))\,\frac{n\log d}{k}\left(\frac{1}{k-1}\frac{\log d}{d}\right)^{\frac{1}{k-1}}\right)
    \]
    independent sets. This bound is asymptotically sharp, even for hypergraphs of arbitrarily large girth, and for $k=2$ it recovers the leading term of the bound of Buys, van den Heuvel, and Kang. Our proof takes a new approach to this problem: we construct a non-uniform distribution on the independent sets via a randomized sampling algorithm and bound its entropy from below.

    Using the same algorithm, we show that every $d$-degenerate triangle-free $k$-uniform hypergraph has fractional chromatic number $O\bigl((d/\log d)^{\frac{1}{k-1}}\bigr)$, which is best possible up to a constant factor. Generalizing a recent result of Brada\v{c}, Fox, Steiner, Sudakov, and Zhang, we also bound the chromatic number of such hypergraphs on $n$ vertices in terms of $d$ and $n$, showing in particular that it is $O_\eta\bigl((d/\log d)^{\frac{1}{k-1}}\bigr)$ whenever $n \le \exp\bigl(d^{(1-\eta)/(k-1)}\bigr)$ for any fixed $\eta\in(0,1)$.
\end{abstract}

\section{Introduction}\label{section: intro}

For a graph $G$ on $n$ vertices with maximum degree $\Delta$, a simple greedy procedure shows that
\begin{equation}\label{eq:greedy}
    \chi(G)\leq \Delta+1 \qquad\text{and}\qquad \alpha(G)\ge \frac{n}{\Delta+1},
\end{equation}
and the bound on $\alpha(G)$ remains true with $\Delta$ replaced by the average degree $d$. Local sparsity conditions, however, can force substantially larger independent sets. Ajtai, Koml\'os, and Szemer\'edi~\cite{ajtai1980note,ajtai1981dense} proved that every triangle-free graph has an independent set of size $\Omega(n\log d/d)$, and Shearer~\cite{shearer1983note,shearer1991note} later showed that the implicit constant can be taken to be $1-o_d(1)$; no further improvement of this constant is known. Similar phenomena have since been established for a wide range of locally sparse graphs and hypergraphs; see, for example,~\cite{AKPSS1982,duke1995uncrowded,alon1996independence,AKSConjecture,dutta2012new,Kttt}.

In this paper, we study related questions for \emph{triangle-free} $k$-uniform hypergraphs. A \emph{triangle} consists of three distinct edges $e,f,g$ and three distinct vertices $u,v,w$ with $u\in e\cap f$, $v\in f\cap g$, and $w\in e\cap g$, such that
\[
    \{u, v, w\}\cap e \cap f \cap g = \emptyset,
\]
and a hypergraph is \emph{triangle-free} if it contains no triangle. For $k=2$, this agrees with the usual notion of a triangle in a graph. We consider a randomized algorithm that takes a $k$-uniform triangle-free hypergraph $\cH$ as input and outputs a random independent set $I$ of $\cH$. Studying the resulting distribution yields a number of results on triangle-free hypergraphs.

Our first main result is an asymptotically sharp lower bound on the number of independent sets in triangle-free $k$-uniform hypergraphs in terms of the average degree (Theorem~\ref{theo: counting}), which extends the result of Buys, van den Heuvel, and Kang~\cite{buys2025triangle} for triangle-free graphs to all uniformities. To prove it, we introduce a new entropy-based approach to this problem.
We also bound the fractional chromatic number in terms of the degeneracy (Theorem~\ref{thm: degenerate}), and we obtain an analogous bound on the chromatic number under a restriction
on the number of vertices (Theorem~\ref{thm: coloring}).

\subsection{Counting independent sets}\label{subsection: background}
Throughout, all logarithms are natural, and we write $o_d(1)$ for a quantity that tends to zero as $d\to\infty$. We write $\cI(\cH)$ for the family of all independent sets of $\cH$, including the empty set, and set $i(\cH)\coloneqq|\cI(\cH)|$; we write $\alpha(\cH)$ for the largest size of an independent set.

Since every subset of an independent set is independent, $i(G)\ge 2^{\alpha(G)}$. In particular, for every triangle-free graph $G$ on $n$ vertices with average degree $d$, Shearer's bound implies that $\log i(G)=\Omega(n\log d/d)$. Improving on this trivial lower bound, Cooper and Mubayi~\cite{cooper2014counting} showed that $\log i(G)=\Omega\left(n(\log d)^2/d\right)$, and Cooper, Dutta, and Mubayi~\cite[Theorem~1]{cooper2014hypergraphs} subsequently showed that
\[
    \log i(G)\ge \left(\frac14-o_d(1)\right)\frac{n(\log d)^2}{d}.
\]
Towards determining the optimal constant, Davies, Jenssen, Perkins, and Roberts~\cite[Theorem~2]{davies2018average} proved that every triangle-free graph $G$ on $n$ vertices with maximum degree $\Delta$ satisfies
\begin{equation}\label{eq:DJPR-counting}
    \log i(G)\ge (1-o_\Delta(1))\frac{n(\log\Delta)^2}{2\Delta},
\end{equation}
and that the constant $1/2$ is best possible. Buys, van den Heuvel, and Kang~\cite[Theorem~1]{buys2025triangle} subsequently replaced the maximum degree by the average degree, showing that every triangle-free graph $G$ on $n$ vertices with average degree $d$ satisfies
\begin{equation}\label{eq:BHK-counting}
    \log i(G)\ge (1-o_d(1))\frac{n(\log d)^2}{2d}.
\end{equation}
As we remark in Section~\ref{subsec:pastappr}, the bound~\eqref{eq:BHK-counting} can also be recovered from~\eqref{eq:DJPR-counting} via the cleaning procedure of Dhawan, Janzer, and Methuku~\cite{Kttt}.

For hypergraphs, Cooper, Dutta, and Mubayi~\cite[Theorem~3]{cooper2014hypergraphs} proved that, for every fixed $k\ge 3$, there exists a constant $a_k>0$ such that every $k$-uniform \textit{linear}\footnote{A hypergraph is \emph{linear} if any two of its edges share at most one vertex.} hypergraph $\cH$ on $n$ vertices with average degree $d\ge 2$ satisfies
\begin{equation}\label{eq:CDM-counting}
    \log i(\cH)\ge a_k\, n\left(\frac{\log d}{d}\right)^{\frac1{k-1}}\log d.
\end{equation}
This follows from their general counting theorem for hereditary classes of hypergraphs, combined with the independence number bound of Duke, Lefmann, and R\"odl~\cite{duke1995uncrowded}. While the bound~\eqref{eq:CDM-counting} is tight up to the value of the constant, the optimal value of $a_k$ was not determined.

Our first main result extends the bound~\eqref{eq:BHK-counting} of Buys, van den Heuvel, and Kang to all uniformities $k\ge 3$ and gives the sharp leading constant for triangle-free hypergraphs. In contrast to~\eqref{eq:CDM-counting}, it does not require linearity.
\begin{theorem}\label{theo: counting}
    Let $k \ge 2$ be an integer. There exist $c_k \in \R$ and $d_0 > 0$ such that, for every $d \ge d_0$ and $n \in \N$, every $n$-vertex $k$-uniform triangle-free hypergraph $\cH$ with average degree at most $d$ satisfies
    \[
    i(\cH) \ge \exp\left(n\left(\frac{1}{k-1}\frac{\log d}{d}\right)^{\frac{1}{k-1}}\left(\frac{\log d}{k} - \frac{k}{k-1}\log\log d + c_k\right)\right).
    \]
\end{theorem}

For $k=2$, Theorem~\ref{theo: counting} recovers the leading term of~\eqref{eq:BHK-counting}.
Moreover, the leading term in Theorem~\ref{theo: counting} is best possible: for every sufficiently large $d$, there exist $n$-vertex $k$-uniform triangle-free hypergraphs with average degree at most $d$ and at most
\[
    \exp\left((1+o_d(1))\,\frac{n\log d}{k}\left(\frac{1}{k-1}\frac{\log d}{d}\right)^{\frac{1}{k-1}}\right)
\]
independent sets. In fact, such hypergraphs exist with arbitrarily large girth.\footnote{For $\ell\ge 2$, an \emph{$\ell$-cycle} in a hypergraph consists of $\ell$ distinct edges $e_1,\dots,e_\ell$ together with distinct vertices $v_1,\dots,v_\ell$ such that $v_i\in e_i\cap e_{i+1}$ for each $1\le i\le\ell$, where $e_{\ell+1}\coloneqq e_1$. The \emph{girth} of a hypergraph is the minimum length of a cycle in it, or $\infty$ if it contains no cycle. A hypergraph is linear if and only if its girth is at least $3$, and every hypergraph of girth at least $4$ is triangle-free; for $k\ge3$, the converse fails, since a triangle-free hypergraph may contain $2$-cycles.} This follows from standard arguments on random hypergraphs; for completeness, we include the details, together with a more precise bound, in Appendix~\ref{appendix}.

In contrast to previous approaches to this problem, our proof of Theorem~\ref{theo: counting} is based on entropy. While entropy has long been used to obtain \emph{upper} bounds on the number of independent sets by bounding from above the entropy of the uniform distribution on independent sets, we use it in the opposite direction, obtaining a \emph{lower} bound by bounding from below the entropy of the non-uniform distribution produced by our randomized sampling algorithm.

More precisely, since every distribution on $\cI(\cH)$ has entropy at most $\log i(\cH)$, to bound $i(\cH)$ from below, it suffices to construct a distribution on $\cI(\cH)$ with large entropy. The output distribution of our randomized algorithm is well suited to this purpose. The algorithm processes the vertices one at a time and decides whether to include each vertex by a single biased coin flip, whose bias depends only on the earlier coin flips. Each coin flip can be read off from the output, since a vertex lies in the output exactly when its coin flip succeeds; hence the output distribution has the same entropy as the sequence of coin flips, which, by the chain rule, is the sum, over all vertices, of the expected entropies of these coin flips. Moreover, the biases are designed so that, apart from a truncation step, they all have the same expected value. If $\cH$ had no edges, every bias would equal this common value, and each vertex would contribute the same fixed amount of entropy. The edges cause the biases to deviate from this value, and the heart of the analysis is to show that each edge costs only a small amount of entropy. We discuss related work, and give a more detailed overview of our approach, in Section~\ref{section: proof overview}.

\subsection{Fractional coloring and degeneracy}\label{subsection: main results}

A hypergraph is \emph{$d$-degenerate} if each of its nonempty subhypergraphs has a vertex of degree at most $d$; equivalently, its vertices admit an ordering, which we call a \emph{$d$-degenerate ordering}, in which each vertex is the last vertex of at most $d$ edges. The \emph{fractional chromatic number} $\chi_f(\cH)$ of a hypergraph $\cH$ is the minimum $q$ for which there exists a probability distribution $\cD$ on $\cI(\cH)$ such that $\pr_{I \sim \cD}(v \in I) \ge 1/q$ for every $v \in V(\cH)$. Accordingly, many upper bounds on $\chi_f(\cH)$ are proved by designing a randomized procedure that outputs an independent set containing each vertex with sufficiently high probability; see, e.g.,~\cite{kelly2024fractional,martinsson2025random,dhawan2026fractional,high_girth,uncrowded}.

Martinsson and Steiner~\cite{martinsson2025random}, confirming a conjecture of Harris~\cite{harris2019some}, proved that every triangle-free $d$-degenerate graph $G$ satisfies $\chi_f(G) \le (4 + o_d(1))\,d/\log d$, and conjectured~\cite[Conjecture~5.2]{martinsson2025random} that the constant $4$ can be replaced by $1$, which would be asymptotically sharp. Allen, Dhawan, and Noel~\cite{high_girth} proved this conjecture for graphs of girth at least $5$, and showed that the bound $(1+o_d(1))\,d/\log d$ cannot be improved even for graphs of arbitrarily large girth.

For hypergraphs, Dhawan~\cite{dhawan2026fractional} proved that every $k$-uniform $d$-degenerate hypergraph $\cH$ of girth at least $4$ satisfies
\begin{equation}
\label{theo: hypergraph girth 4}
    \chi_f(\cH) \le (1+o_d(1))\left(\frac{k}{k-1}\right)\left(k(k-1)^2\,\frac{d}{\log d}\right)^{\frac{1}{k-1}},
\end{equation}
improving the bound obtained from the alteration method by a factor of order $(\log d)^{\frac{1}{k-1}}$, and conjectured that every such hypergraph satisfies
\begin{equation}
\label{eq: uncrowdedub}
    \chi_f(\cH) \le (1+o_d(1)) {\left((k-1)\, \frac{d}{\log d}\right)^{\frac{1}{k-1}}}.
\end{equation}
For $k=2$, this is precisely the conjecture of Martinsson and Steiner mentioned earlier. Dhawan, Li, Methuku, Vo, and Yuan~\cite{uncrowded} and, independently, Yu and Zhang~\cite{yu2026trianglefree} recently confirmed this conjecture under the stronger assumption that $\cH$ has girth at least $5$; following~\cite{AKPSS1982}, we call such hypergraphs \emph{uncrowded}. Dhawan, Li, Methuku, Vo, and Yuan also showed that~\eqref{eq: uncrowdedub} is asymptotically sharp by providing a matching construction. For $k\ge 3$, however, both girth assumptions force $\cH$ to be linear, whereas triangle-free hypergraphs may contain $2$-cycles. Dhawan~\cite{dhawan2026fractional} conjectured that~\eqref{theo: hypergraph girth 4} remains valid for all triangle-free hypergraphs up to a constant factor depending only on $k$. Our second main result confirms this conjecture.

\begin{theorem}\label{thm: degenerate}
    Let $k \ge 2$ be an integer, and let $\eps>0$. There exists $d_0 \in \N$ such that, for every $d \geq d_0$ and $n \in \N$, every $n$-vertex $k$-uniform $d$-degenerate triangle-free hypergraph $\cH$ satisfies
    \[
    \chi_f(\cH) \le (1+\eps) \left(\frac{k}{k-1}\right) {\left(k(k-1)\, \frac{d}{\log d}\right)^{\frac{1}{k-1}}}.
    \]
    Moreover, there is a $\mathrm{poly}(n, d)$-time algorithm that samples an independent set $I \subseteq V(\cH)$ such that, for each $v \in V(\cH)$,
    \[
    \pr(v\in I) \ge (1-\eps) {\left(1-\frac{1}{k}\right)} {\left(\frac{1}{k(k-1)} \, \frac{\log d}{d}\right)^{\frac{1}{k-1}}}.
    \]
\end{theorem}

For $k=2$, Theorem~\ref{thm: degenerate} recovers the bound of Martinsson and Steiner. For $k\ge3$, it applies to all triangle-free hypergraphs, including non-linear ones, and improves~\eqref{theo: hypergraph girth 4} by a factor of $(k-1)^{\frac{1}{k-1}}$ even for hypergraphs of girth at least~$4$.

\subsection{Coloring applications}\label{subsection: coloring}
A \emph{proper coloring} of a $k$-uniform hypergraph $\cH$ is an assignment of colors to $V(\cH)$ under which no edge is monochromatic, and the \emph{chromatic number} $\chi(\cH)$ is the fewest colors used by any proper coloring of $\cH$. Johansson~\cite{Joh_triangle} showed that every triangle-free graph of maximum degree $\Delta$ satisfies $\chi(G)=O(\Delta/\log\Delta)$,\footnote{Johansson's argument is usually cited as a DIMACS Technical Report, but we are not aware of any surviving copy of it; a version of the proof is given by Molloy and Reed~\cite{MolloyReed}.} and Molloy~\cite{Molloy} improved this to $(1+o_\Delta(1))\,\Delta/\log\Delta$, matching an earlier bound of Kim~\cite{Kim95} for graphs of girth at least $5$; see~\cite{KangKelly2023nibble} for a survey. For $k$-uniform hypergraphs, the Lov\'asz Local Lemma gives $\chi(\cH)=O(\Delta^{\frac{1}{k-1}})$, and bounds of the form $O_k\bigl((\Delta/\log\Delta)^{\frac{1}{k-1}}\bigr)$ were obtained by Frieze and Mubayi~\cite{frieze2013coloring} for hypergraphs of girth at least $4$, and, for triangle-free hypergraphs, by Cooper and Mubayi~\cite{cooper2015list} for $k=3$ and by Li and Postle~\cite{lipostle2022} for all $k\ge3$; see~\cite{iliopoulos2021improved,DMV26coloring,yu2026list,bennett2024chromatic} for results focusing on the optimal leading constant.

Since the greedy bound~\eqref{eq:greedy} on $\chi(G)$ holds with the degeneracy $d$ in place of $\Delta$, it is natural to ask whether these results admit analogues in terms of degeneracy. Without further assumptions, the answer is negative: Alon, Krivelevich, and Sudakov~\cite{AKSConjecture} observed that a modification of Tutte's construction produces triangle-free $d$-degenerate graphs with chromatic number $d+1$, and, for $k\ge 3$, Wood~\cite{wood2014hypergraph} constructed $k$-uniform $d$-degenerate hypergraphs with chromatic number $d + 1$. Such examples, however, necessarily have many vertices. Our first coloring result shows that the local lemma bound holds with $\Delta$ replaced by $d$ provided that $n$ is not too large, for all $k$-uniform hypergraphs.

\begin{theorem}\label{thm: random greedy}
Let $k\ge2$ be an integer. For every $d\in\N$ and $n\in\N$, every $n$-vertex $k$-uniform $d$-degenerate hypergraph $\cH$ satisfies
\[
    \chi(\cH)\le\max\left\{\left\lceil2e^{\frac{2}{k-1}}d^{\frac{1}{k-1}}\right\rceil,\,\left\lceil2\log n\right\rceil\right\}.
\]
In particular, if $\log n\le e^{\frac{2}{k-1}}d^{\frac{1}{k-1}}$, then $\chi(\cH)\le\left\lceil2e^{\frac{2}{k-1}}d^{\frac{1}{k-1}}\right\rceil$.
\end{theorem}

Consequently, for $k\ge3$ and $d\ge2^{\frac{k-1}{k-2}}e^{\frac{2}{k-2}}$, every $k$-uniform $d$-degenerate hypergraph with chromatic number $d+1$ has more than $e^{d/2}$ vertices.

For triangle-free graphs, Brada\v{c}, Fox, Steiner, Sudakov, and Zhang~\cite[Theorem~1.1]{bradavc2026coloring} recently showed that there are absolute constants $c, C>0$ such that every triangle-free $d$-degenerate graph $G$ on $n\le 2^{cd}$ vertices satisfies $\chi(G) \le Cd/\log(d/\log n)$. We obtain the following hypergraph analogue.
\begin{theorem}\label{thm: coloring}
Let $k\ge2$ be an integer.
There exists $C>0$ such that, for every $d\in\N$ and $n\in\N$, every $n$-vertex $k$-uniform $d$-degenerate triangle-free hypergraph $\cH$ satisfies
\begin{equation}\label{eq:tradeoff}
 \chi(\cH)\le C\left(\frac{d}{\log\left(e+d^{\frac{1}{k-1}}/\log(2n)\right)}\right)^{\frac{1}{k-1}}+C\log(2n).
\end{equation}
\end{theorem}

If $\log(2n)\le d^{\frac{1}{k-1}}/e$, then the first term in~\eqref{eq:tradeoff} dominates, and so
\[
    \chi(\cH)\le2C\left(\frac{d}{\log\left(d^{\frac{1}{k-1}}/\log(2n)\right)}\right)^{\frac{1}{k-1}}.
\]
In particular, for $k=2$, Theorem~\ref{thm: coloring} recovers the bound of Brada\v{c} et al.\ up to the value of the constant. More generally, if $\eta\in(0,1)$ is fixed, $d$ is sufficiently large, and $n\le\exp\bigl(d^{(1-\eta)/(k-1)}\bigr)$, then Theorem~\ref{thm: coloring} gives $\chi(\cH)=O_{k,\eta}\bigl((d/\log d)^{\frac{1}{k-1}}\bigr)$, strictly generalizing the bound of Li and Postle~\cite{lipostle2022} for this regime of $n$.

We note that our analysis uses triangle-freeness only to exclude triangles of a particular form, determined by the vertex ordering used by our algorithm, so Theorems~\ref{theo: counting}, \ref{thm: degenerate}, and~\ref{thm: coloring} in fact hold under a weaker assumption; see Remark~\ref{remark: forbidden configurations}.

\subsection{Notation and terminology}\label{subsection: notation}

Throughout the rest of the paper, we use the following basic notation. For $n \in \N$, we let $[n] \defeq \set{1, \ldots, n}$.
For a hypergraph $\cH$, its vertex and edge sets are denoted by $V(\cH)$ and $E(\cH)$, respectively.
For a vertex $v \in V(\cH)$, $\deg_{\cH}(v) \coloneqq |\set{e \in E(\cH)\,:\, v \in e}|$ denotes the degree of $v$; we drop the subscript $\cH$ when the context is clear.
We say $u \neq v$ is a neighbor of $v$ if $\set{u, v} \subseteq e$ for some edge $e\in E(\cH)$.
For a subset $U \subseteq V(\cH)$, the subhypergraph induced by $U$ is denoted by $\cH[U]$.

Fix an ordering $(v_1,\ldots,v_n)$ of $V(\cH)$, and for each $i\in[n]$, let $\cH_i \coloneqq \cH[\{v_1, \ldots, v_i\}]$ and let $d_L(v_i)\coloneqq\deg_{\cH_i}(v_i)$ be the number of edges whose last vertex is $v_i$; thus, the ordering is $d$-degenerate if and only if $d_L(v_i)\le d$ for every $i\in[n]$.
For an edge $e \in E(\cH)$ and $i \in [n]$, we write $e_{<i} \coloneqq e \cap \{v_1, \ldots, v_{i-1}\}$, $e_{\le i} \coloneqq e \cap \{v_1, \ldots, v_i\}$, $e_{>i} \coloneqq e \cap \{v_{i+1}, \ldots, v_n\}$, and $e_{\ge i} \coloneqq e \cap \{v_i, \ldots, v_n\}$.

For each $i\in[n]$, we define the \emph{right-neighborhood} of $v_i$, denoted by $N_R(v_i)$, to be the set of all vertices $v_j$ with $j > i$ such that there exists an edge $e \in E(\cH)$ with $e_{\ge i}=\{v_i,v_j\}$; we let $E^{ij}$ denote the set of all such edges $e$.
In this case, $v_i$ and $v_j$ are, respectively, the \emph{penultimate} and \emph{final} vertices of $e$. We refer to the vertices in $N_R(v_i)$ as the \emph{right-neighbors} of $v_i$. Similarly, for each $i\in[n]$, we define the \emph{left-neighborhood} of $v_i$, denoted by $N_L(v_i)$, to be the set of all vertices $v_j$ for which $v_i$ is a right-neighbor of $v_j$, that is, $N_L(v_i) \coloneqq \{v_j\,:\,v_i\in N_R(v_j)\}$; we also
refer to the vertices in $N_L(v_i)$ as the \emph{left-neighbors} of $v_i$.

\noindent \textbf{Note added.}
While preparing this manuscript, we learned that Yu and Zhang~\cite{yu2026trianglefree} independently proved Theorem~\ref{thm: degenerate} using a different approach.

\section{Proof overview}\label{section: proof overview}
In this section, we give an overview of our proof technique, which we illustrate mainly in the context of counting independent sets (Theorem~\ref{theo: counting}). Given a probability distribution \(\mathcal D\) on a finite set \(\Omega\), the \textit{entropy} of \(\mathcal D\) is
\[
H(\mathcal D)\coloneqq-\sum_{\omega\in\Omega}\pr_{X\sim\mathcal D}(X=\omega)\log\pr_{X\sim\mathcal D}(X=\omega).
\]
Roughly speaking, \(H(\mathcal D)\) measures how spread out \(\mathcal D\) is: the more uneven the probabilities, the smaller the entropy. In particular, \(H(\mathcal D)\le\log|\Omega|\), with equality if and only if \(\mathcal D\) is uniform. Consequently, for any hypergraph \(\mathcal H\) and any probability distribution \(\mathcal D\) on \(\mathcal I(\mathcal H)\),
\[
\log i(\mathcal H)\ge H(\mathcal D).
\]
Thus, to bound $i(\mathcal{H})$ from below, it suffices to construct a distribution on $\mathcal I(\mathcal H)$ with large entropy. While this principle is natural, the \textit{challenge} is to construct a distribution that is explicit enough for its entropy to be estimated, and whose entropy is large enough to capture not only the correct order of magnitude of $\log i(\mathcal{H})$ but also the sharp leading constant. Note that such a distribution need not resemble the uniform distribution on $\mathcal{I}(\mathcal{H})$; indeed, the one we construct is in general far from uniform.

The rest of this section is structured as follows. We first review previous methods for counting independent sets in triangle-free graphs in Section~\ref{subsec:pastappr}. We then describe our randomized sampling algorithm, which produces the desired distribution, and the analysis of its entropy in Section~\ref{subsection: overview counting}, and finally discuss how the method adapts to fractional coloring in Section~\ref{subsec:fracoverview} and to the chromatic number in Section~\ref{subsec:coloroverview}.

\subsection{Prior approaches}\label{subsec:pastappr}
We begin with the graph case. For triangle-free graphs, there are essentially three approaches in the literature to bounding the number of independent sets from below.
\begin{itemize}
    \item \emph{Passing to a random subgraph.} Cooper and Mubayi~\cite{cooper2014counting}, and later Cooper, Dutta, and Mubayi~\cite{cooper2014hypergraphs}, deduce a counting bound, in terms of the \textit{average degree}, from the independence number. Roughly, let $G'$ be the subgraph of $G$ induced by a random set that includes each vertex independently with probability $p$. If $G'$ typically contains an independent set of size $s$, then $G$ must have roughly $p^{-s}$ independent sets, since each independent set of $G$ of size $s$ survives in $G'$ with probability only $p^s$; that is, $\log i(G)$ is at least roughly $s\log(1/p)$. The best choice of $s$ is the independence number $\alpha(G')$, which they bound from below by Shearer's bound~\cite{shearer1983note}. Optimizing over $p$ then yields $\log i(G) \ge \left(\tfrac14 - o_d(1)\right) n(\log d)^2/d$, which falls short of the optimal constant $1/2$ in~\eqref{eq:BHK-counting}.

    \item \emph{The occupancy method.} Davies, Jenssen, Perkins, and Roberts~\cite{davies2018average} instead analyze the \emph{occupancy fraction} $\E_\lambda[|I|]/|V(G)|$, where $I$ is an independent set sampled from the hard-core model at fugacity $\lambda$, that is, with probability proportional to $\lambda^{|I|}$. This quantity is related to the logarithmic derivative of the independence polynomial $Z_G(\lambda) \coloneqq \sum_{I\in\cI(G)}\lambda^{|I|}$, so a lower bound on it can be integrated over $\lambda$ to bound $Z_G(1) = i(G)$ from below. This yields the optimal constant $1/2$ in~\eqref{eq:DJPR-counting}, but only in terms of the \textit{maximum degree} $\Delta$.

    \item \emph{Shearer-style induction.} Buys, van den Heuvel, and Kang~\cite{buys2025triangle} extend Shearer's elegant inductive argument~\cite{shearer1983note} for the independence number to the independence polynomial. Roughly, they apply the identity $Z_G(\lambda) = Z_{G-x}(\lambda) + \lambda\,Z_{G-N[x]}(\lambda)$ to a uniformly random vertex $x$, and control, on average, how the number of vertices and the average degree change when passing to $G - x$ and $G - N[x]$. This yields the optimal constant $1/2$ in terms of the \textit{average degree}, as in~\eqref{eq:BHK-counting}. Davies~\cite{davies2026local} extends this inductive approach to locally $r$-colorable graphs by tracking the change in a suitable \emph{potential function} during each inductive step.
\end{itemize}

We remark that the average-degree bound~\eqref{eq:BHK-counting} can alternatively be recovered from the maximum-degree bound~\eqref{eq:DJPR-counting} via the cleaning procedure of Dhawan, Janzer, and Methuku~\cite{Kttt}, which repeatedly deletes a vertex of maximum degree until the maximum degree is at most $(1+o(1))$ times the average degree; see~\cite[\S5.2]{Kttt} and~\cite[Lemma~3.1]{yu2026hypergraph}. Thus the two bounds are equivalent, up to the $o(1)$ terms.

For $k$-uniform hypergraphs with $k \ge 3$, the bound~\eqref{eq:CDM-counting} for linear hypergraphs is obtained essentially by the first approach, using the bound of Duke, Lefmann, and R\"odl~\cite{duke1995uncrowded} on the independence number in place of Shearer’s bound. As in the graph case, however, while this argument establishes the correct order of magnitude, it does not give the optimal constant. The other two approaches are tailored to graphs and, as far as we are aware, do not readily generalize to hypergraphs.

Our approach is different from those above. As described earlier, we bound from below the entropy of the output distribution of a randomized algorithm that samples an independent set. This gives the optimal constant for every $k \ge 2$, in terms of the \textit{average degree}, and requires only triangle-freeness.

Entropy has long been used to obtain \emph{upper} bounds on the number of independent sets. In a pioneering work, Kahn~\cite{kahn2001entropy} proved a sharp upper bound for $d$-regular bipartite graphs by bounding the entropy of a \emph{uniformly} random independent set \textit{from above} using Shearer’s lemma~\cite{chung1986some}, and his approach has since led to many counting results; see, e.g.,~\cite{galvin2004weighted, krueger2026lipschitz, kahn2020number}. Our approach runs in the opposite direction, with a \emph{non-uniform} distribution whose entropy we bound \textit{from below}. Lower bounds of this kind have appeared for other structures, e.g., Hamilton cycles~\cite{cuckler2009hamiltonian} and perfect matchings~\cite{kwan2026counting} in Dirac (hyper)graphs, and $n$-queens configurations~\cite{SIMKIN2023109127}, and here we adapt this perspective to counting independent sets via our randomized sampling algorithm.

\subsection{The randomized sampling algorithm}\label{subsection: overview counting}
We now sketch our distribution $\mathcal{D}$ and how we bound its entropy. Let $\mathcal{H}$ be a triangle-free hypergraph, and let $\cD$ be the output distribution of a randomized algorithm that samples an independent set $I$ of $\cH$. This procedure builds on a line of randomized algorithms for sampling independent sets introduced by Martinsson and Steiner~\cite{martinsson2025random} for triangle-free graphs and extended to hypergraphs in~\cite{dhawan2026fractional,uncrowded, yu2026trianglefree}. Specifically, it is the algorithm of Dhawan, Li, Methuku, Vo, and Yuan~\cite{uncrowded} for uncrowded hypergraphs, where it is stated for linear hypergraphs; the algorithm itself, however, does not require linearity, only their analysis does.

Fix an arbitrary ordering $v_1, \ldots, v_n$ of $V(\cH)$. Each vertex starts with weight $p_0(v) \coloneqq \alpha$, and the vertices are processed in order. When $v_i$ is processed, it is added to $I$ with probability
\[
    q_i \coloneqq p_{i-1}(v_i)\,\I\{p_{i-1}(v_i)<\hp\},
\]
where $\hp$ is a threshold parameter. Once a vertex's weight reaches $\hp$, it is frozen and never updated again; otherwise, for each $j > i$, the weight of $v_j$ is updated according to whether some edge $e \supseteq \set{v_i, v_j}$ satisfies $e \setminus \set{v_i, v_j} \subseteq I$, that is, whether $v_i$ and $v_j$ are the only two vertices of $e$ not yet in $I$:
\begin{itemize}
    \item if there is no such edge, then $p_i(v_j) \coloneqq p_{i-1}(v_j)$;
    \item if there is such an edge and $v_i \in I$, then $p_i(v_j) \coloneqq 0$, so that $I$ remains independent;
    \item if there is such an edge and $v_i \notin I$, then $p_i(v_j) \coloneqq p_{i-1}(v_j)/(1-q_i)$.
\end{itemize}
The boost in the last case ensures that each weight $p_i(v_j)$ is a martingale in $i$; in particular, $\E[p_{i-1}(v_i)] = \alpha$ for every $i$.

Let $a_i$ be the indicator of the event $v_i \in I$. Since $I$ and $(a_1, \ldots, a_n)$ determine each other, the chain rule for entropy gives
\[
    H(\cD) = \sum_{i=1}^n H(a_i \mid a_1, \ldots, a_{i-1}) \ge \sum_{i=1}^n \E[-q_i\log q_i],
\]
where we use that $a_i = 1$ with conditional probability $q_i$ and drop the nonnegative term $-(1-q_i)\log(1-q_i)$.
Recall that $d_L(v_i)$ denotes the number of edges whose last vertex in the ordering is $v_i$. The key estimate is that
\begin{equation}\label{eq: overview key lemma}
    \E[-q_i \log q_i] \ge \alpha\log(1/\alpha) - (1+\hp)\,\alpha^k\, d_L(v_i) - \alpha\log(1/\hp).
\end{equation}
Intuitively, the initial weight \(p_0(v_i)=\alpha\) gives the first term \(\alpha\log(1/\alpha)\). As the algorithm proceeds, each of the \(d_L(v_i)\) edges, for which \(v_i\) is the last vertex, can cause its weight to be set to zero when the other \(k-1\) vertices all lie in \(I\); this happens with probability roughly \(\alpha^{k-1}\), and the weight of \(v_i\) is roughly \(\alpha\), suggesting a cost of about \(\alpha^k\) per edge. The final term accounts for the loss from setting \(q_i\) to zero when the weight reaches the threshold \(\hat p\). Tracking the entropy of the weights in this way goes back to Johansson's proof of his theorem on triangle-free graphs~\cite{Joh_triangle} (see also~\cite{MolloyReed}), and similar analyses of random independent set algorithms appear in~\cite{dhawan2026fractional, uncrowded, ramsey, dhawan2026fractional_DP}.

Note that triangle-freeness is needed to control the expected cost per edge. The key is that, under this assumption, processing a vertex \(v_t\notin e\) cannot update the weights of two distinct vertices of \(e\). Thus, when processing \(v_t\), we can express the conditional expectation of the product of weights on the vertices of \(e\) as the product of their conditional expectations, and then apply the martingale property of each weight.

A key feature of~\eqref{eq: overview key lemma} is that the loss at $v_i$ depends only on $d_L(v_i)$. Since every edge has exactly one last vertex, $\sum_{i=1}^n d_L(v_i) = |E(\cH)| \le nd/k$ for \emph{every} ordering of $V(\cH)$, and summing~\eqref{eq: overview key lemma} over $i$ gives
\[
    H(\cD) \ge n\left(\alpha \log\left(\frac{\hp}{\alpha}\right) - (1+\hp)\,\frac{d\,\alpha^k}{k}\right).
\]
Choosing $\alpha \coloneqq \bigl(\frac{1}{k-1}\frac{\log d}{d}\bigr)^{\frac{1}{k-1}}$ and $\hp \coloneqq \frac{k(k-1)}{\log d}$ yields Theorem~\ref{theo: counting}.
Thus the \textit{average-degree} dependence in Theorem~\ref{theo: counting} enters directly through the edge count, and we need neither a cleaning step, as in Dhawan, Janzer, and Methuku~\cite{Kttt}, nor a random choice of vertex, as in Buys, van den Heuvel, and Kang~\cite{buys2025triangle}. In particular, the argument works for any vertex ordering.

\subsection{Fractional coloring}\label{subsec:fracoverview}

For Theorem~\ref{thm: degenerate}, we run the same algorithm along a $d$-degenerate ordering, so that $d_L(v_i) \le d$ for every $i$. Instead of summing over $i$, we apply the same per-vertex entropy estimate (before truncating at $\hp$; see Lemma~\ref{lemma: entropy}) to bound each marginal individually:
\[
    \pr(v_i \in I) = \E[q_i] \ge \alpha - \frac{(1+\hp)\,\alpha^k\, d}{\log (\hp/\alpha)}.
\]
Choosing $\alpha \coloneqq \bigl(\frac{1}{k(k-1)}\frac{\log d}{d}\bigr)^{\frac{1}{k-1}}$ and $\hp \coloneqq \alpha^{\eps/10}$, where $\eps\in(0,1)$ is as in Theorem~\ref{thm: degenerate}, gives
$\pr(v_i\in I) \ge (1-\eps)(1-\frac1k)\,\alpha$ for every $i$, as claimed in Theorem~\ref{thm: degenerate}.

We remark that, for uncrowded hypergraphs, Dhawan, Li, Methuku, Vo, and Yuan~\cite{uncrowded} obtain an asymptotically sharp bound on the fractional chromatic number by analyzing the same algorithm through the second moment \(\E[p_{i-1}(v_i)^2]\). Their analysis, however, relies on linearity and the absence of certain \(3\)- and \(4\)-cycles, and does not readily extend to triangle-free hypergraphs.
As discussed above, our entropy-based analysis requires only triangle-freeness, although a constant-factor gap remains between the upper and lower bounds on the fractional chromatic number; we discuss this further in Section~\ref{section: concluding remarks}.

\subsection{Coloring degenerate hypergraphs}
\label{subsec:coloroverview}

The proof of Theorem~\ref{thm: random greedy} colors the vertices randomly with $q$ colors along a $d$-degenerate ordering. We show that, with positive probability, every vertex has an available color when it is processed.

For Theorem~\ref{thm: coloring}, we follow Brada\v{c}, Fox, Steiner, Sudakov, and Zhang~\cite{bradavc2026coloring} and argue by induction on $d$. We repeatedly sample independent sets with our algorithm, use them as color classes, and delete them until the remaining hypergraph is $(d/2)$-degenerate. To show that the degeneracy halves, we track, for each vertex $v$, the sets $e - v$ over the edges $e$ whose last vertex is $v$. Such a set is \emph{destroyed} once one of its vertices is selected, that is, added to the sampled independent set. For $k=2$, these sets are singletons, so the events that distinct sets are destroyed are roughly independent. For $k\ge3$, however, a single selected vertex may lie in many of these sets, so the number of sets destroyed in a round may have a heavy upper tail. Since we need only a lower bound, we instead assign each set a \emph{representative} among its vertices, and we count only the sets whose representative is selected. A key step in our proof shows that the representatives can be chosen so that no vertex represents more than about $d^{(k-2)/(k-1)}$ sets. Consequently, the number of sets destroyed through their representatives has bounded increments and, owing to the threshold $\hp$ in our algorithm, a light upper tail, so a Chernoff-type bound applies. A union bound over the vertices then forces $\hp = \Theta(1/\log n)$, which is the source of the restriction on the number of vertices in Theorem~\ref{thm: coloring}.

Triangle-freeness is used only in the analysis of our sampling algorithm. The rest of the argument requires only a sampler for induced subhypergraphs that selects each vertex with probability $\Omega(\alpha)$, and with conditional probability at most $\hp$ given the history. Our approach therefore gives a template for bounding the chromatic number of other hereditary classes of degenerate hypergraphs that admit such a sampler.

\section{The random independent set algorithm}\label{section: algorithm}

In this section, we formally describe our random independent set algorithm and prove certain key properties; see Section~\ref{subsection: overview counting} for an informal description of the procedure.

\medskip
\begin{breakablealgorithm}
\caption{Random independent set algorithm for triangle-free hypergraphs}\label{algorithm: iset triangle-free}
\begin{flushleft}
\noindent\makebox[4.5em][l]{\textbf{Input}:}%
\parbox[t]{\dimexpr\linewidth-4.5em\relax}{%
An $n$-vertex $k$-uniform triangle-free hypergraph $\cH$, a vertex ordering $(v_1, \ldots, v_n)$, and parameters $\alpha, \hp$ satisfying $0 < \alpha < \hp < 1/2$.}

\smallskip

\noindent\makebox[4.5em][l]{\textbf{Output}:}%
\parbox[t]{\dimexpr\linewidth-4.5em\relax}{%
An independent set $I \subseteq V(\cH)$.
}
\end{flushleft}

\smallskip

\begin{itemize}
\item \textbf{Initialize:} Set $I = B_0 = \emptyset$.
For each $i \in [n]$, set $p_0(v_i) = \alpha$.

\item \textbf{Iterate:} For $i = 1, \ldots, n$, do the following:
\begin{enumerate}[itemsep=3pt, label=(\arabic{enumi}), ref=\arabic{enumi}]
\item\label{step: bad skip} If $v_i\in B_{i-1}$, set $a_i=0$ and $p_i(v_j)=p_{i-1}(v_j)$ for all $j$.
\item If $v_i\not\in B_{i-1}$, do the following:
\begin{enumerate}[itemsep=3pt, label=(\alph{enumii}), ref=\arabic{enumi}.\alph{enumii}]
\item\label{step: no update} For each $j$ such that $v_j \notin N_R(v_i) \setminus B_{i-1}$, set $p_i(v_j) = p_{i-1}(v_j)$.
\item\label{step: coin flip} Let $a_{i} \sim \Ber(p_{i-1}(v_i))$. If $a_{i} = 1$, add $v_i$ to $I$.
\item For each $v_j \in N_R(v_i)\setminus B_{i-1}$, do the following:
\begin{enumerate}[itemsep=3pt, label=(\roman{enumiii}), ref=\arabic{enumi}.\alph{enumii}.\roman{enumiii}]
\item\label{step: prefix fail} If every $e \in E^{ij}$ satisfies $e_{< i} \not\subseteq I$, set $p_i(v_j) = p_{i-1}(v_j)$.
\item\label{step: set zero} If $e_{< i} \subseteq I$ for some $e \in E^{ij}$ and $a_{i} = 1$, set $p_i(v_j) = 0$.
\item\label{step: weight boost} If $e_{< i} \subseteq I$ for some $e \in E^{ij}$ and $a_{i} = 0$, set $p_i(v_j) = \frac{p_{i-1}(v_j)}{1 - p_{i-1}(v_i)}$.
\end{enumerate}
\end{enumerate}
\item\label{step: bad update} Set $B_i=\{v_j\,:\,p_i(v_j)\ge \hp\}$.
\end{enumerate}
\end{itemize}
\end{breakablealgorithm}
\medskip

Let $\cF_i$ denote the history of the procedure through the end of the $i$-th iteration.
Note that once a vertex enters $B_i$, its weight is frozen, so $B_0 \subseteq B_1 \subseteq \dots \subseteq B_n$, and every weight is at most $\hp/(1-\hp) < 1$ (since an update increases a weight below $\hp$ by a factor of at most $1/(1-\hp)$).
Moreover, the output $I$ is indeed an independent set: for any edge $e \in E(\cH)$ with penultimate vertex $v_i$ and final vertex $v_j$, if $e \setminus \{v_j\} \subseteq I$, then $v_i \notin B_{i-1}$, $a_i = 1$, and $e_{< i} \subseteq I$, so either $v_j \in B_{i-1} \subseteq B_{j-1}$ or Step~\ref{step: set zero} sets $p_i(v_j) = 0$ (which then remains $0$); in either case $v_j \notin I$.
The following lemma shows that, for each fixed $j$, the weights $p_i(v_j)$ form a martingale in $i$.

\begin{lemma}\label{lemma: potential}
    For each $j \in [n]$ and each $i \in [j-1]$, we have $\E[p_i(v_j) \,|\, \cF_{i-1}] = p_{i-1}(v_j)$.
\end{lemma}

\begin{proof}
    Fix $j \in [n]$ and $i \in [j-1]$.
    If $v_i \in B_{i-1}$, then $p_i(v_j) = p_{i-1}(v_j)$ by Step~\ref{step: bad skip}, so we may assume that $v_i \notin B_{i-1}$.
    If $v_i \notin N_L(v_j)$, then $v_j \notin N_R(v_i)$, and so $p_i(v_j) = p_{i-1}(v_j)$ by Step~\ref{step: no update}.
    Similarly, if $v_j \in B_{i-1}$, then $v_j \notin N_R(v_i) \setminus B_{i-1}$, and again $p_i(v_j) = p_{i-1}(v_j)$ by Step~\ref{step: no update}.
    We may therefore assume that $v_i \in N_L(v_j)$ and $v_j \notin B_{i-1}$.
    If $e_{< i} \not\subseteq I$ for every $e \in E^{ij}$, then $p_i(v_j) = p_{i-1}(v_j)$ by Step~\ref{step: prefix fail}.
    Finally, suppose that $e_{< i} \subseteq I$ for some $e \in E^{ij}$. Then, by Steps~\ref{step: set zero} and~\ref{step: weight boost},
    \begin{align*}
        \E[p_i(v_j) \,|\, \cF_{i-1}]
        &= p_{i-1}(v_i) \cdot 0 + (1 - p_{i-1}(v_i)) \cdot \frac{p_{i-1}(v_j)}{1 - p_{i-1}(v_i)} = p_{i-1}(v_j),
    \end{align*}
    which completes the proof.
\end{proof}

We define the \emph{entropy} at $v_j$ after the $i$-th iteration to be
\[h_i(v_j) = -p_i(v_j)\log p_i(v_j),\]
with the usual convention that $0 \log 0 = 0$.
The following lemma bounds the expected entropy just before $v_j$ is processed.

\begin{lemma}\label{lemma: entropy}
    For $0 < \hp < 1/2$, we have $\E[h_{j-1}(v_j)] \ge h_0(v_j) - (1+\hp)d_L(v_j)\alpha^k$.
\end{lemma}

For the proof, we define the \emph{energy} of each edge $e \in E(\cH)$ after the $i$-th iteration as follows:
\[\xi_i(e) = \I\left\{e_{\le i} \subseteq I,\, e_{> i} \cap B_i = \emptyset\right\}\prod_{u \in e_{> i}}p_i(u).\]
The main step toward Lemma~\ref{lemma: entropy} is the following.

\begin{lemma}\label{lemma: entropy wrt i}
    For $0 < \hp < 1/2$ and $0 \leq i \leq j - 1$, we have
    \[\E[h_{j-1}(v_j) \mid \cF_i] \geq h_i(v_j) - (1+\hp)\sum_{i < \ell < j}\sum_{e \in E^{\ell j}}\xi_i(e).\]
\end{lemma}

\begin{proof}
\stepcounter{ForClaims}
\renewcommand{\theForClaims}{\ref*{lemma: entropy wrt i}}
    We proceed by backward induction on $i$.
    The case $i = j-1$ is trivial, since both sides equal $h_{j-1}(v_j)$.
    Now suppose that the claim holds for some $1 \leq i \leq j-1$; we prove it for $i - 1$.
    By the tower property and the induction hypothesis, we have
    \begin{align}
        \E[h_{j-1}(v_j) \mid \cF_{i-1}] &= \E\left[\E[h_{j-1}(v_j) \mid \cF_i] \mid \cF_{i-1}\right] \nonumber \\
        &\ge \E\left[ h_i(v_j) - (1+\hp)\sum_{i < \ell < j}\sum_{e \in E^{\ell j}}\xi_i(e) \,\bigg|\, \cF_{i-1}\right] \nonumber \\
        &= \E[ h_i(v_j)\mid \cF_{i-1}] - (1+\hp)\sum_{i < \ell < j}\sum_{e \in E^{\ell j}}\E[\xi_i(e)\mid \cF_{i-1}].\label{eq: induction}
    \end{align}
    We bound each term above separately.

    \begin{claim}\label{claim: entropy expectation}
        $\E[ h_i(v_j)\mid \cF_{i-1}] \ge h_{i-1}(v_j) - (1+\hp)\sum_{e \in E^{ij}}\xi_{i-1}(e)$.
    \end{claim}
    \begin{claimproof}
        If $v_i \notin N_L(v_j)$, $v_i \in B_{i-1}$, or $v_j \in B_{i-1}$, then $h_i(v_j) = h_{i-1}(v_j)$ and the claim is trivial.
        We may therefore assume that $v_i \in N_L(v_j)$ and $\set{v_i, v_j} \cap B_{i - 1} = \emptyset$.
        Let $A$ denote the event that $e_{< i} \subseteq I$ for some $e \in E^{ij}$. Then
        \begin{align*}
            \E[ h_i(v_j)\mid \cF_{i-1}] &= (1 - \I\{A\})h_{i-1}(v_j) \\
            &\qquad \qquad - \I\{A\}\left(p_{i - 1}(v_i)\cdot (0\log 0) + (1-p_{i-1}(v_i))\cdot \frac{p_{i-1}(v_j)}{1 - p_{i-1}(v_i)}\log\left(\frac{p_{i-1}(v_j)}{1 - p_{i-1}(v_i)}\right)\right) \\
            &= (1 - \I\{A\})h_{i-1}(v_j) - \I\{A\}p_{i-1}(v_j)\log\left(\frac{p_{i-1}(v_j)}{1 - p_{i-1}(v_i)}\right) \\
            &= h_{i-1}(v_j) - \I\{A\}p_{i-1}(v_j)\log\left(\frac{1}{1 - p_{i-1}(v_i)}\right).
        \end{align*}
        Since $v_i \notin B_{i-1}$, we have $p_{i - 1}(v_i) < \hp < 1/2$, and so $1 - p_{i - 1}(v_i) \geq \exp(-(1+\hp)p_{i - 1}(v_i))$.
        Combining this with the union bound $\I\{A\} \le \sum_{e \in E^{ij}}\I\{e_{< i} \subseteq I\}$, we obtain
        \begin{align*}
            \E[ h_i(v_j)\mid \cF_{i-1}] &\ge h_{i-1}(v_j) - (1+\hp)\I\{A\}p_{i - 1}(v_i)p_{i-1}(v_j) \\
            &\ge h_{i-1}(v_j) - (1+\hp)\sum_{e \in E^{ij}}\I\{e_{< i} \subseteq I\}p_{i - 1}(v_i)p_{i-1}(v_j) \\
            &= h_{i-1}(v_j) - (1+\hp)\sum_{e \in E^{ij}}\xi_{i-1}(e),
        \end{align*}
        as desired.
    \end{claimproof}

    \begin{claim}\label{claim: energy expectation}
        $\E[\xi_i(e)\mid \cF_{i-1}] \le \xi_{i-1}(e)$.
    \end{claim}
    \begin{claimproof}
        If $e_{< i} \not\subseteq I$ or $e_{\ge i} \cap B_{i-1} \neq \emptyset$, then $\xi_{i-1}(e) = \xi_i(e) = 0$ (recall that $B_{i-1} \subseteq B_i$), and the claim is trivial.
        We may therefore assume that $e_{< i} \subseteq I$ and $e_{\ge i} \cap B_{i-1} = \emptyset$.
        We consider two cases, depending on whether $v_i \in e$.
        \begin{itemize}
            \item \textbf{Case 1:} $v_i \in e$.
            Suppose first that there exist $v_t\in e_{>i}\cap N_R(v_i)$ and $f\in E^{it}$ such that $f_{<i}\subseteq I$. Then
            $\I\left\{e_{\le i} \subseteq I,\, e_{> i} \cap B_i = \emptyset\right\}p_i(v_t) = 0$:
            if $v_i \notin I$, the indicator is $0$, and if $v_i \in I$, the edge $f$ causes the algorithm to set $p_i(v_t)=0$.
            Hence $\xi_i(e) = 0$, and the claim holds.
            If no such pair $v_t,f$ exists, no weight on $e_{>i}$ changes during the $i$-th iteration. Since $v_i$ is added to $I$ with probability $p_{i-1}(v_i)$, we have
            \begin{align*}
                \E[\xi_i(e)\mid \cF_{i-1}] &= \E\left[\I\left\{e_{\le i} \subseteq I,\, e_{> i} \cap B_i = \emptyset\right\}\prod_{u \in e_{> i}}p_i(u)\,\Big|\, \cF_{i-1}\right] \\
                &= \I\left\{e_{< i} \subseteq I,\, e_{\ge i} \cap B_{i-1} = \emptyset\right\}p_{i-1}(v_i)\prod_{u \in e_{> i}}p_{i-1}(u) = \xi_{i-1}(e),
            \end{align*}
            as desired.

            \item \textbf{Case 2:} $v_i \notin e$.
            In this case, $e_{\le i} = e_{< i}$ and $e_{> i} = e_{\ge i}$. Since $B_{i-1} \subseteq B_i$, we have
            \begin{align*}
                \E[\xi_i(e)\mid \cF_{i-1}] &= \E\left[\I\left\{e_{< i} \subseteq I,\, e_{\ge i} \cap B_i = \emptyset\right\}\prod_{u \in e_{\ge i}}p_i(u)\,\Big|\, \cF_{i-1}\right] \\
                &\le \I\left\{e_{< i} \subseteq I,\, e_{\ge i} \cap B_{i-1} = \emptyset\right\}\E\left[\prod_{u \in e_{\ge i}}p_i(u)\,\Big|\, \cF_{i-1}\right].
            \end{align*}
            If $N_R(v_i) \cap e_{\ge i} = \emptyset$, then none of the weights on the right-hand side change during the $i$-th iteration, so the right-hand side is precisely $\xi_{i-1}(e)$.
            Now suppose that $N_R(v_i) \cap e_{\ge i} \neq \emptyset$.
            We claim that $|N_R(v_i) \cap e_{\ge i}| = 1$.
            Suppose, for contradiction, that $|N_R(v_i) \cap e_{\ge i}| \ge 2$.
            Let $v_\ell, v_{\ell'}$ be two such vertices with $i < \ell < \ell'$, and let $e_\ell \in E^{i\ell}$ and $e_{\ell'} \in E^{i\ell'}$ be arbitrary.
            Since $v_\ell$ and $v_{\ell'}$ are the final vertices of $e_\ell$ and $e_{\ell'}$, respectively, the edges $e_\ell$ and $e_{\ell'}$ are distinct. Moreover, since $v_i \notin e$, the edge $e$ is distinct from both.
            Finally, since $\ell < \ell'$, we have $v_{\ell'} \notin e_\ell$, and since $v_i$ is the penultimate vertex of $e_{\ell'}$, we have $v_\ell \notin e_{\ell'}$.
            Therefore, the edges $e, e_\ell, e_{\ell'}$ together with the vertices $v_i, v_\ell, v_{\ell'}$ form a triangle, a contradiction.
            (See Fig.~\ref{fig:triangle} for an illustration.)

            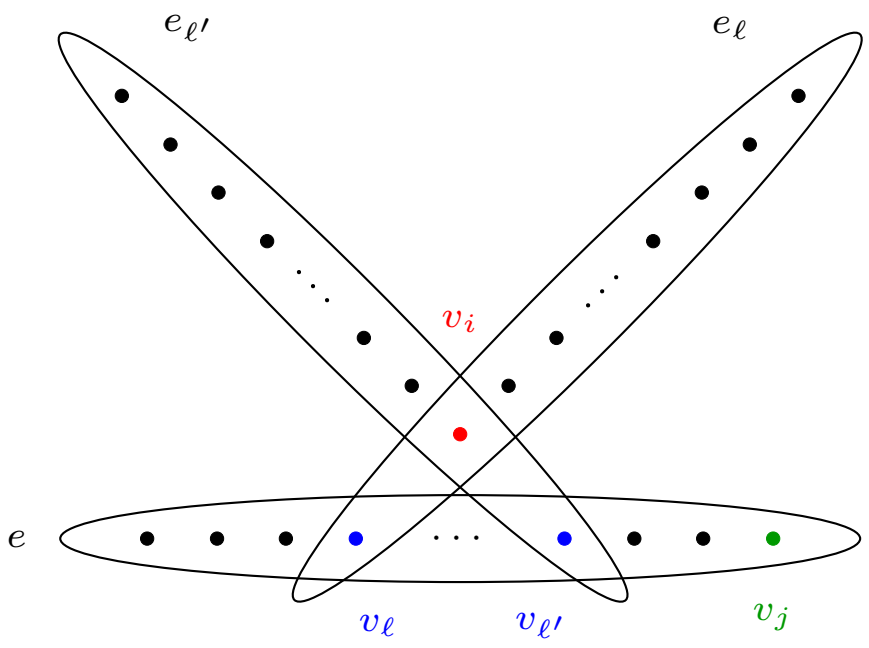
\begin{figure}[htb!]
                \centering
                \begin{tikzpicture}[
                  x=0.6cm, y=0.6cm,
                  vtx/.style={circle, fill=black, draw=black, line width=0.15pt,
                              inner sep=0pt, minimum size=2.5pt},
                  lbl/.style={font=\scriptsize}, scale=1.15
                ]
                  \coordinate (e0) at (0,0);
                  \coordinate (x)  at (2,0);   
                  \coordinate (y)  at (4,0);   
                  \coordinate (vj) at (6,0);   
                  \coordinate (vi) at (3,1);   
                  \coordinate (a) at ($(x)!4.2426!(vi)$);
                  \coordinate (b) at ($(y)!4.2426!(vi)$);

                  \hedge{e0}{vj}
                  \hedge{x}{a}
                  \hedge{y}{b}

                  \foreach \t in {0, 0.67, 1.33, 4.67, 5.33}
                    \node[vtx] at (\t,0) {};
                  \foreach \f in {1.464, 1.923, 2.850, 3.316, 3.776, 4.2426} {
                    \node[vtx] at ($(x)!\f!(vi)$) {};
                    \node[vtx] at ($(y)!\f!(vi)$) {};
                  }

                  \node[vtx, fill=red, draw=red]                       at (vi) {};
                  \node[vtx, fill=blue, draw=blue]                     at (x)  {};
                  \node[vtx, fill=blue, draw=blue]                     at (y)  {};
                  \node[vtx, fill=green!60!black, draw=green!60!black] at (vj) {};

                  \node[lbl] at (3,0) {$\cdots$};
                  \node[lbl, rotate=45]  at ($(x)!2.39!(vi)$) {$\cdots$};
                  \node[lbl, rotate=-45] at ($(y)!2.39!(vi)$) {$\cdots$};

                  \node[lbl] at ($(e0)+(-0.75cm,0)$)       {$e$};
                  \node[lbl] at ($(a)+(135:0.55cm)$)       {$e_{\ell}$};
                  \node[lbl] at ($(b)+(45:0.55cm)$)        {$e_{\ell'}$};
                  \node[lbl] at ($(vi)+(0,0.65cm)$)        {$\color{red}v_i$};
                  \node[lbl] at ($(x)+(0.13cm,-0.5cm)$)      {$\color{blue}v_{\ell}$};
                  \node[lbl] at ($(y)+(-0.13cm,-0.5cm)$)      {$\color{blue}v_{\ell'}$};
                  \node[lbl] at ($(vj)+(0,-0.45cm)$)       {$\color{green!60!black}v_j$};
                \end{tikzpicture}
                \caption{A triangle $e, e_\ell, e_{\ell'}$ together with $v_i, v_\ell, v_{\ell'}$.}
                \label{fig:triangle}
            \end{figure}

            Let $v_\ell$ be the unique vertex of $e_{\ge i}$ in $N_R(v_i)$.
            Since the weights of the other vertices in $e_{\ge i}$ do not change during the $i$-th iteration, we have
            \begin{align*}
                \E[\xi_i(e)\mid \cF_{i-1}] &\le \I\left\{e_{< i} \subseteq I,\, e_{\ge i} \cap B_{i-1} = \emptyset\right\}\E\left[\prod_{u \in e_{\ge i}}p_i(u)\,\Big|\, \cF_{i-1}\right] \\
                &= \I\left\{e_{< i} \subseteq I,\, e_{\ge i} \cap B_{i-1} = \emptyset\right\}\E\left[p_i(v_\ell)\mid \cF_{i-1}\right]\prod_{\substack{u \in e_{\ge i} \\ u \ne v_\ell}}p_{i-1}(u) \\
                &= \I\left\{e_{< i} \subseteq I,\, e_{\ge i} \cap B_{i-1} = \emptyset\right\}\prod_{u \in e_{\ge i}}p_{i-1}(u) = \xi_{i-1}(e),
            \end{align*}
            where the last step follows from Lemma~\ref{lemma: potential}.
        \end{itemize}
        Since these cases are exhaustive, the proof is complete.
    \end{claimproof}

    Combining Claims~\ref{claim: entropy expectation} and~\ref{claim: energy expectation} with~\eqref{eq: induction} completes the proof.
\end{proof}

\begin{proof}[Proof of Lemma~\ref{lemma: entropy}]
    We apply Lemma~\ref{lemma: entropy wrt i} with $i = 0$.
    Note that $E^{\ell j} = \emptyset$ whenever $v_\ell \notin N_L(v_j)$, and that $\xi_0(e) = \alpha^{k}$ for every edge $e$. Therefore,
    \begin{align*}
        h_0(v_j) - \E\left[h_{j-1}(v_j)\right] \le (1+\hp)\sum_{\ell = 1}^{j-1}\sum_{e\in E^{\ell j}}\alpha^{k} = (1+\hp)d_L(v_j)\alpha^{k},
    \end{align*}
    which completes the proof.
\end{proof}

\begin{remark}\label{remark: forbidden configurations}
In the analysis of Algorithm~\ref{algorithm: iset triangle-free}, triangle-freeness is used only once: in Case~2 of the proof of Claim~\ref{claim: energy expectation}, to show that $|N_R(v_i)\cap e|\le1$ for every edge $e$ with $v_i\notin e$. Consequently, Lemmas~\ref{lemma: potential}, \ref{lemma: entropy}, and~\ref{lemma: entropy wrt i} hold for every $k$-uniform hypergraph $\cH$ and every ordering $(v_1,\dots,v_n)$ of $V(\cH)$ such that
\begin{equation}\label{eq: forbidden configuration}
    |N_R(v_i)\cap e|\le1\qquad\text{for every } i\in[n] \text{ and every } e\in E(\cH) \text{ with } v_i\notin e.
\end{equation}
In words, no vertex has two right-neighbors that lie together in an edge not containing it. As shown in the proof of Claim~\ref{claim: energy expectation}, any violation of~\eqref{eq: forbidden configuration} yields a triangle (see Fig.~\ref{fig:triangle}), so~\eqref{eq: forbidden configuration} holds for every ordering of a triangle-free hypergraph. However,~\eqref{eq: forbidden configuration} excludes only triangles of a special form: a vertex $u$ that is the penultimate vertex of two of the edges, whose last vertices are the other two vertices of the triangle. For $k=2$, every triangle has this form with $u$ its first vertex in the ordering, so~\eqref{eq: forbidden configuration} is equivalent to triangle-freeness; for $k\ge3$, it is strictly weaker.

The proofs of Theorems~\ref{theo: counting} and~\ref{thm: degenerate} use triangle-freeness only through these lemmas. Hence Theorem~\ref{theo: counting} holds for every $k$-uniform hypergraph with average degree at most $d$ that admits an ordering satisfying~\eqref{eq: forbidden configuration}, and Theorem~\ref{thm: degenerate} holds for every $k$-uniform hypergraph that admits a $d$-degenerate ordering satisfying~\eqref{eq: forbidden configuration}. Moreover, if an ordering of $V(\cH)$ satisfies~\eqref{eq: forbidden configuration}, then so does the inherited ordering of $\cH[U]$ for every $U\subseteq V(\cH)$, since every edge of $\cH[U]$ has the same penultimate and last vertices in both orderings. As the proof of Theorem~\ref{thm: coloring} runs the algorithm only on induced subhypergraphs with the inherited ordering, Theorem~\ref{thm: coloring} also extends, with minor changes to the statements in Section~\ref{subsection: proof of coloring}, to every $k$-uniform hypergraph that admits a $d$-degenerate ordering satisfying~\eqref{eq: forbidden configuration}.
\end{remark}

\section{Counting independent sets: proof of Theorem~\ref{theo: counting}}

In this section, we prove Theorem~\ref{theo: counting}.
For the reader's convenience, we restate it here.

\begin{theorem*}[Restatement of Theorem~\ref{theo: counting}]

    Let $k \ge 2$ be an integer. There exist $c_k \in \R$ and $d_0 > 0$ such that, for every $d \ge d_0$ and $n \in \N$, every $n$-vertex $k$-uniform triangle-free hypergraph $\cH$ with average degree at most $d$ satisfies
    \[
    i(\cH) \ge \exp\left(n\left(\frac{1}{k-1}\frac{\log d}{d}\right)^{\frac{1}{k-1}}\left(\frac{\log d}{k} - \frac{k}{k-1}\log\log d + c_k\right)\right).
    \]
\end{theorem*}

Let $\cH$ be an $n$-vertex $k$-uniform triangle-free hypergraph with average degree at most $d$, where $d \ge d_0$ and $d_0$ is sufficiently large. Throughout, we set
\begin{equation}\label{eq: alpha and hp for counting}
    \alpha\coloneqq\left(\frac{1}{k-1}\frac{\log d}{d}\right)^{\frac{1}{k-1}}\qquad\text{and}\qquad\hp\coloneqq\frac{k(k-1)}{\log d},
\end{equation}
and we note that $\alpha<\hp<1/2$ since $d$ is large.

Let $\cD$ denote the distribution on $\cI(\cH)$ of the random independent set produced by Algorithm~\ref{algorithm: iset triangle-free}, and let $H(\cD)$ denote its entropy. Since the entropy of any distribution supported on $\cI(\cH)$ is at most that of the uniform distribution on $\cI(\cH)$, we have
\begin{equation}\label{eqn: entropy counting}
    \log i(\cH) \ge H(\cD).
\end{equation}
It therefore suffices to bound $H(\cD)$ from below, which we do by exposing the vertices $v_1, \ldots, v_n$ one at a time. Let $h(x)\coloneqq-x\log x$ for $x\in[0,1]$, with the convention $0\log 0 = 0$.

\begin{lemma}\label{lemma: entropy chain}
For each $i\in [n]$, let $q_i\coloneqq p_{i-1}(v_i)\,\I\{p_{i-1}(v_i)<\hp\}$. Then
\begin{equation}\label{eqn: sumh(q_i)}
     H(\cD)\geq\sum_{i=1}^{n}\E[h(q_i)].
\end{equation}
\end{lemma}

\begin{proof}
Let $(a_1,\dots, a_n)$ be the random vector generated by Algorithm~\ref{algorithm: iset triangle-free}. If $I$ denotes the output of the algorithm, then $v_i\in I$ if and only if $a_i = 1$, so $I$ and $(a_1,\dots,a_n)$ determine each other and $H(\cD) = H(a_1,\dots,a_n)$. By the chain rule for entropy,
\[
    H(a_1,\dots, a_n) = \sum_{i=1}^n H(a_i\mid a_1,\dots, a_{i-1}).
\]
Conditioned on $a_1, \ldots, a_{i-1}$, $a_i = 1$ with probability $q_i$, so
\[
    H(a_i\mid a_1,\dots, a_{i-1}) = \E\left[h(q_i) + h(1-q_i)\right] \ge \E[h(q_i)],
\]
where the inequality uses $h(1-q_i)\ge 0$ as $0\le q_i\le 1$. Summing over $i$ completes the proof.
\end{proof}

We next bound each term on the right-hand side of~\eqref{eqn: sumh(q_i)}.

\begin{lemma}\label{lemma: h(q_i) lb}
For every $i\in [n]$,
\begin{equation}\label{eqn: h(q_i)lb}
    h(q_i)\ge -p_{i-1}(v_i)\log p_{i-1}(v_i) + p_{i-1}(v_i)\log \hp.
\end{equation}
\end{lemma}

\begin{proof}
Write $p\coloneqq p_{i-1}(v_i)$. If $p<\hp$, then $q_i = p$, and~\eqref{eqn: h(q_i)lb} holds because $p\log\hp\le 0$. If $p\ge\hp$, then $q_i = 0$ and $h(q_i) = 0$, while $-p\log p + p\log\hp = -p\log(p/\hp) \le 0$. In both cases~\eqref{eqn: h(q_i)lb} holds.
\end{proof}

Recall from Section~\ref{section: algorithm} that $h_{i-1}(v_i) \coloneqq -p_{i-1}(v_i)\log p_{i-1}(v_i)$, so that $h_0(v_i) = -\alpha\log\alpha$. Taking expectations in~\eqref{eqn: h(q_i)lb}, and applying Lemma~\ref{lemma: entropy} together with $\E[p_{i-1}(v_i)] = \alpha$ from Lemma~\ref{lemma: potential}, we obtain
\[
    \E[h(q_i)]\ge \alpha\log\left(\frac{1}{\alpha}\right) - (1+\hp)\,d_L(v_i)\,\alpha^k + \alpha\log \hp.
\]
Summing over $i\in[n]$, and using~\eqref{eqn: sumh(q_i)} and $\sum_{i=1}^n d_L(v_i) = |E(\cH)| \le nd/k$, we get
\begin{equation}\label{eqn: H lb raw}
    H(\cD)\ge n\alpha\log\left(\frac{\hp}{\alpha}\right)-(1+\hp)\,\alpha^k\,\frac{nd}{k}
    = n\alpha\left(\log\left(\frac{\hp}{\alpha}\right)-\frac{(1+\hp)\,d\,\alpha^{k-1}}{k}\right).
\end{equation}
We now substitute the values of $\alpha$ and $\hp$. Since $d\,\alpha^{k-1} = \frac{\log d}{k-1}$ and $\hp\log d = k(k-1)$,
\[
    \frac{(1+\hp)\,d\,\alpha^{k-1}}{k} = \frac{\log d}{k(k-1)} + 1.
\]
Moreover,
\[
    \log\left(\frac{1}{\alpha}\right) = \frac{\log d + \log(k-1) - \log\log d}{k-1}
    \qquad\text{and}\qquad
    \log \hp = \log\bigl(k(k-1)\bigr) - \log\log d.
\]
Combining these identities with~\eqref{eqn: H lb raw} and using $\frac{1}{k-1}-\frac{1}{k(k-1)} = \frac{1}{k}$, we conclude that
\[
H(\cD) \ge n\left(\frac{1}{k-1}\frac{\log d}{d}\right)^{\frac{1}{k-1}}\left(\frac{\log d}{k} - \frac{k}{k-1}\log\log d + c_k\right),
\]
where $c_k \coloneqq \log\left(k\,(k-1)^{\frac{k}{k-1}}\right) - 1$.
By~\eqref{eqn: entropy counting}, the same lower bound holds for $\log i(\cH)$; that is,
\[
    i(\cH) \ge \exp\left(n\left(\frac{1}{k-1}\frac{\log d}{d}\right)^{\frac{1}{k-1}}\left(\frac{\log d}{k} - \frac{k}{k-1}\log\log d + c_k\right)\right),
\]
as desired.

\section{Fractional coloring: proof of Theorem~\ref{thm: degenerate}}\label{section: fractional coloring}

We first recall the statement of Theorem~\ref{thm: degenerate}.

\begin{theorem*}[Restatement of Theorem~\ref{thm: degenerate}]
    Let $k \ge 2$ be an integer, and let $\eps>0$ be arbitrary. There exists $d_0 \in \N$ such that, for every $d \ge d_0$ and $n \in \N$, every $n$-vertex $k$-uniform $d$-degenerate triangle-free hypergraph $\cH$ satisfies
    \[
    \chi_f(\cH) \le (1+\eps) \left(\frac{k}{k-1}\right) {\left(k(k-1)\, \frac{d}{\log d}\right)^{\frac{1}{k-1}}}.
    \]
    Moreover, there is a $\mathrm{poly}(n, d)$-time algorithm that samples an independent set $I \subseteq V(\cH)$ such that, for each $v \in V(\cH)$,
    \[
    \pr(v\in I) \ge (1-\eps) {\left(1-\frac{1}{k}\right)} {\left(\frac{1}{k(k-1)} \, \frac{\log d}{d}\right)^{\frac{1}{k-1}}}.
    \]
\end{theorem*}

Fix $k \ge 2$ and $\eps > 0$. Without loss of generality, we may assume that $\eps < 1$. Set $\eta = \eps/10$, choose $d_0$ sufficiently large in terms of $k$ and $\eps$, and fix $d \ge d_0$.
Let $\cH$ be an $n$-vertex $k$-uniform triangle-free hypergraph satisfying the conditions of Theorem~\ref{thm: degenerate}.

We run Algorithm~\ref{algorithm: iset triangle-free} with a $d$-degenerate ordering of the vertices and with
\[\alpha \coloneqq \left(\frac{\log d}{k(k-1)d}\right)^{\frac{1}{k-1}} \qquad \text{and} \qquad \hp \coloneqq \alpha^\eta.\]
A vertex $v_j$ is added to $I$ precisely when it is not bad at the start of the $j$-th iteration and $a_j = 1$. Therefore,
\begin{align}
    \pr(v_j\in I) = \E\left[p_{j-1}(v_j)\,\I\left\{v_j \notin B_{j-1}\right\}\right] &= \E\left[p_{j-1}(v_j)\right] -  \E\left[p_{j-1}(v_j)\,\I\left\{v_j \in B_{j-1}\right\}\right] \nonumber \\
    &= \alpha - \E\left[p_{j-1}(v_j)\,\I\left\{v_j \in B_{j-1}\right\}\right], \label{eq: lb on prob}
\end{align}
where the last step follows from Lemma~\ref{lemma: potential}.
We bound the second term using the entropy estimate, as in Dhawan~\cite{dhawan2026fractional}.
We have
\begin{align*}
    \E\left[p_{j-1}(v_j)\,\I\left\{v_j \in B_{j-1}\right\}\right]
    &\le \frac{\E\left[ p_{j-1}(v_j) \I\left\{v_j \in B_{j-1}\right\} \log (p_{j-1}(v_j)/\alpha)\right]}{\log (\hp/\alpha)} \\
    &\le \frac{\E\left[p_{j-1}(v_j)\log (p_{j-1}(v_j)/\alpha)\right]}{\log(\hp/\alpha)}.
\end{align*}
The first inequality holds because $p_{j-1}(v_j) \ge \hp$ whenever $v_j \in B_{j-1}$. The second holds because the random variable $p_{j-1}(v_j)\log (p_{j-1}(v_j)/\alpha)$ is nonnegative. Indeed, in each iteration of Algorithm~\ref{algorithm: iset triangle-free}, a weight is either set to $0$, left unchanged, or increased. Hence either $p_{j-1}(v_j) = 0$, in which case the term vanishes, or $p_{j-1}(v_j) \ge \alpha$.
Expanding the logarithm, we obtain
\begin{align*}
\E\left[p_{j-1}(v_j)\,\I\left\{v_j \in B_{j-1}\right\}\right]
&\le \frac{\E\left[p_{j-1}(v_j)\log (p_{j-1}(v_j)/\alpha)\right]}{\log(\hp/\alpha)} \\
&= \frac{\E\left[p_{j-1}(v_j)\log(1/\alpha)\right] + \E\left[p_{j-1}(v_j)\log p_{j-1}(v_j)\right]}{\log(\hp/\alpha)} \\
&= \frac{h_0(v_j) - \E\left[h_{j-1}(v_j)\right]}{\log(\hp/\alpha)} \le \frac{(1+\hp)d_L(v_j)\alpha^k}{\log(\hp/\alpha)},
\end{align*}
where we used Lemmas~\ref{lemma: potential} and~\ref{lemma: entropy}.
Combining this with~\eqref{eq: lb on prob}, we obtain
\begin{equation}\label{eq: lb on prob in terms of alpha and hp}
\pr(v_j \in I) \ge \alpha \left(1 - \frac{(1+\hp)d_L(v_j)\alpha^{k-1}}{\log(\hp/\alpha)}\right).
\end{equation}
This estimate holds for every $0<\alpha<\hp<1/2$. We now use our choices of $\alpha$ and $\hp$.
Since $d_L(v_j) \le d$, we have
\[
d_L(v_j)\alpha^{k-1} \le d\left(\frac{\log d}{k(k-1)d}\right) = \frac{\log d}{k(k-1)},
\]
and
\[
\log\left(\frac{\hp}{\alpha}\right)
=\frac{1-\eta}{k-1}\bigl(\log d-\log\log d+\log(k(k-1))\bigr)
\ge\frac{(1-2\eta)\log d}{k-1}
\]
for $d$ sufficiently large. Increasing $d_0$ so that $\hp\le\eta$, and using $0<\eta<1/10$, gives
\[
\frac{(1+\hp)d_L(v_j)\alpha^{k-1}}{\log(\hp/\alpha)}
\le \frac{1+\eta}{k(1-2\eta)}
\le \frac{1+5\eta}{k}.
\]
Combining this with~\eqref{eq: lb on prob in terms of alpha and hp} yields
\[\pr(v_j \in I) \ge \alpha \left(1 - \frac{(1+5\eta)}{k}\right) \ge \frac{1}{1+\eps}\left(1 - \frac{1}{k}\right)\left(\frac{1}{k(k-1)}\frac{\log d}{d}\right)^{\frac{1}{k-1}},\]
completing the proof for the bound on $\chi_f(\cH)$.
Furthermore, since $(1+\eps)^{-1}\ge1-\eps$, this proves the sampling bound. For fixed $k$, a $d$-degenerate ordering can be found greedily in $\mathrm{poly}(n,d)$ time, and Algorithm~\ref{algorithm: iset triangle-free} then runs in $\mathrm{poly}(n,d)$ time, since $|E(\cH)|\le nd$ and each edge is examined $O(1)$ times. This completes the proof of Theorem~\ref{thm: degenerate}.

For ordinary coloring in Section~\ref{section: coloring}, we will also need a conditional upper bound on the probability that a vertex is selected. The following proposition gives this bound together with a lower bound on the unconditional selection probability.

\begin{proposition}\label{prop: weaker fractional for ordinary coloring}
    Let $k\ge 2$ be an integer, let $d \in \N$ and $n\in\N$, and let $\cH$ be an $n$-vertex $k$-uniform $d$-degenerate triangle-free hypergraph. Fix a $d$-degenerate ordering $(v_1,\dots,v_n)$ of its vertices. Suppose that $0<\alpha<\hp<1/2$ and
    \[
        (1+\hp)d\alpha^{k-1}\le \frac12\log\left(\frac{\hp}{\alpha}\right).
    \]
    Run Algorithm~\ref{algorithm: iset triangle-free} with this ordering and parameters $\alpha$ and $\hp$, and let $I$ be the resulting independent set. Then for every $j\in[n]$,
    \[
    \pr(v_j\in I)\ge\frac{\alpha}{2}
    \qquad\text{and}\qquad
    \pr(v_j\in I\mid\cF_{j-1})\le\hp,
    \]
    where $\cF_{j-1}$ is the history through iteration $j-1$.
\end{proposition}

\begin{proof}
    Since $d_L(v_j)\le d$, the hypothesis and~\eqref{eq: lb on prob in terms of alpha and hp} give
    \[
        \pr(v_j\in I)
        \ge \alpha\left(1-\frac{(1+\hp)d_L(v_j)\alpha^{k-1}}
        {\log(\hp/\alpha)}\right)
        \ge\frac{\alpha}{2}.
    \]
    Conditional on $\cF_{j-1}$, the algorithm skips $v_j$ if it is bad. Otherwise, it selects $v_j$ with probability equal to its current weight, which is below $\hp$. This gives the conditional upper bound.
\end{proof}

\section{Coloring degenerate hypergraphs: proofs of Theorems~\ref{thm: random greedy} and~\ref{thm: coloring}}\label{section: coloring}

In this section, we prove our results on the chromatic number. We first prove Theorem~\ref{thm: random greedy} in Section~\ref{subsection: random greedy}, using a random greedy coloring; this argument does not require the hypergraph to be triangle-free. We then prove Theorem~\ref{thm: coloring} in Section~\ref{subsection: proof of coloring}, using Theorem~\ref{thm: random greedy} together with our independent set sampling algorithm (Algorithm~\ref{algorithm: iset triangle-free}).

\subsection{Proof of Theorem~\ref{thm: random greedy}}\label{subsection: random greedy}

We restate Theorem~\ref{thm: random greedy} here for the reader's convenience.

\begin{theorem*}[Restatement of Theorem~\ref{thm: random greedy}]
Let $k\ge2$ be an integer. For every $d\in\N$ and $n\in\N$, every $n$-vertex $k$-uniform $d$-degenerate hypergraph $\cH$ satisfies
\[
    \chi(\cH)\le\max\left\{\left\lceil2e^{\frac{2}{k-1}}d^{\frac{1}{k-1}}\right\rceil,\,\left\lceil2\log n\right\rceil\right\}.
\]
In particular, if $\log n\le e^{\frac{2}{k-1}}d^{\frac{1}{k-1}}$, then $\chi(\cH)\le\left\lceil2e^{\frac{2}{k-1}}d^{\frac{1}{k-1}}\right\rceil$.
\end{theorem*}
\begin{proof}
    Let $k$, $d$, $n$, and $\cH$ be as in Theorem~\ref{thm: random greedy}, and for convenience of notation, let
\[
q\coloneqq\max\left\{\left\lceil2e^{\frac{2}{k-1}}d^{\frac{1}{k-1}}\right\rceil,\,\left\lceil2\log n\right\rceil\right\}.
\]
Fix a $d$-degenerate ordering $(v_1,\dots,v_n)$ of $V(\cH)$ and let $\cH_i=\cH[\{v_1,\dots,v_i\}]$, i.e., $\cH$ induced by the first $i$ vertices. We color the vertices with colors from $[q]$ one at a time in this order using the following random process, and let the resulting coloring be denoted by $\varphi:V(\cH)\to [q]$. At the $i$-th step we process the vertex $v_i$. Let the set of forbidden colors for $v_i$ be denoted by
\[\mathrm{Forb}(v_i)\coloneqq \{c\in [q]\,:\,\text{ there exists $e\in E(\cH_i)$ with $v_i\in e$, and $\varphi(e\setminus\{v_i\}) =\{c\}$\}}.\]
If $|\mathrm{Forb}(v_i)|\le q/2$, we give $v_i$ a color chosen uniformly at random from $[q]\setminus\mathrm{Forb}(v_i)$; otherwise, we give $v_i$ a color chosen uniformly at random from $[q]$ and say that $v_i$ \emph{fails}.
Clearly, if no vertex fails, then $\varphi$ is a proper coloring. It therefore suffices to show that, with positive probability, no vertex fails.

Note that, given $\varphi(v_1),\dots,\varphi(v_{i-1})$, the color of $v_i$ is chosen uniformly at random from a set of at least $q/2$ colors. Consequently, for every color $c$,
\begin{equation}\label{eq: greedy step}
\pr\left(\varphi(v_i)=c\mid\varphi(v_1),\dots,\varphi(v_{i-1})\right)\le\frac{2}{q}.
\end{equation}
Fix $i\in[n]$, write $v\coloneqq v_i$, and let $s\coloneqq\lfloor q/2\rfloor+1$.
If $v$ fails, then $|\mathrm{Forb}(v)|\ge s$, and consequently there are distinct edges $e_1,\dots,e_s\in E(\cH_i)$ containing $v$ such that the sets $e_r-v$ are monochromatic with pairwise distinct colors. In particular, these sets must be pairwise disjoint.

We now fix $s$ edges $e_1,\dots, e_s\in E(\cH_i)$ containing $v$ such that the sets $e_r-v$ are pairwise disjoint, and for each $r\in[s]$, let $a_r$ be the first vertex of $e_r-v$ in the ordering.  We first claim that
\[\pr(\varphi(u)=\varphi(a_r) \text{ for each $u\in (e_r\setminus \{a_r,v\})$ and each $r\in [s]$ }) \le (2/q)^{(k-2)s}.\]
Indeed, note that $a_r$ precedes $u$ for every $u\in e_r\setminus \{v,a_r\}$, and every $r\in [s]$. Since the sets $e_r\setminus \{v,a_r\}$ are pairwise disjoint, applying~\eqref{eq: greedy step} to these $(k-2)s$ vertices in increasing order, together with the chain rule, gives the above bound. In other words, the probability that all the sets $e_r-v$ are monochromatic is at most $(2/q)^{(k-2)s}$.

As $v$ is the last vertex of at most $d$ edges of $\cH_i$, there are at most $\binom{d}{s}$ choices of $\{e_1,\dots,e_s\}$, and so
\[
\pr(v\text{ fails})\le\binom{d}{s}\left(\frac{2}{q}\right)^{(k-2)s}\le\left(\frac{ed}{s}\right)^{s}\left(\frac{2}{q}\right)^{(k-2)s}\le\left(\frac{2^{k-1}ed}{q^{k-1}}\right)^{s}\le e^{-s}<e^{-q/2},
\]
where we use $s>q/2$ twice, and $q^{k-1}\ge2^{k-1}e^2d$ in the penultimate inequality.
By the union bound, the probability that some vertex fails is less than $n\,e^{-q/2}\le1$, completing the proof.
\end{proof}

\begin{remark}
For $k\ge3$, Theorem~\ref{thm: random greedy} shows that every $k$-uniform $d$-degenerate hypergraph $\cH$ with $\chi(\cH)=d+1$ and $d\ge2^{\frac{k-1}{k-2}}e^{\frac{2}{k-2}}$ has more than $e^{d/2}$ vertices. In particular, the $k$-uniform $d$-degenerate hypergraphs with chromatic number $d+1$ constructed by Wood~\cite{wood2014hypergraph}, which show that the general bound $O\bigl(\Delta(\cH)^{\frac{1}{k-1}}\bigr)$ fails with $\Delta(\cH)$ replaced by the degeneracy $d$, necessarily have exponentially many vertices in $d$.
\end{remark}

\subsection{Proof of Theorem~\ref{thm: coloring}}\label{subsection: proof of coloring}

We restate Theorem~\ref{thm: coloring} here for the reader's convenience.

\begin{theorem*}[Restatement of Theorem~\ref{thm: coloring}]
Let $k\ge2$ be an integer.
There exists $C>0$ such that, for every $d\in\N$ and $n\in\N$, every $n$-vertex $k$-uniform $d$-degenerate triangle-free hypergraph $\cH$ satisfies
\[
\chi(\cH)\le C\left(\frac{d}{\log\left(e+d^{\frac{1}{k-1}}/\log(2n)\right)}\right)^{\frac{1}{k-1}}+C\log(2n).
\]
\end{theorem*}

Our argument follows the strategy of Brada\v{c}, Fox, Steiner, Sudakov, and Zhang~\cite{bradavc2026coloring} for graphs and proceeds by induction on $d$.
If $d$ is small compared with $(\log(2n))^{k-1}$, Theorem~\ref{thm: random greedy} gives a proper coloring with $O(\log(2n))$ colors. Otherwise, we repeatedly sample an independent set using the algorithm of Proposition~\ref{prop: weaker fractional for ordinary coloring}, assign it a new color, and delete it.
Lemma~\ref{lemma: degeneracy reduction} shows that a suitable number of rounds leaves an induced subhypergraph that is $\lfloor d/2\rfloor$-degenerate, to which we apply the induction hypothesis.

\begin{lemma}\label{lemma: degeneracy reduction}
Let $k\ge2$ be an integer, and let $d\in\N$ and $n\in\N$ satisfy $d^{\frac{1}{k-1}}\ge4e^6\log(2n)$.
Then, for every $k$-uniform $d$-degenerate triangle-free hypergraph $\cH$ on at most $n$ vertices, there are pairwise disjoint independent sets $I_1,\dots,I_\ell$ of $\cH$ such that the subhypergraph of $\cH$ induced by $V(\cH)\setminus(I_1\cup\dots\cup I_\ell)$ is $\lfloor d/2\rfloor$-degenerate and
\begin{equation}\label{eq: number of rounds}
\ell\le396\left(\frac{d}{\log\left(e+d^{\frac{1}{k-1}}/\log(2n)\right)}\right)^{\frac{1}{k-1}}.
\end{equation}
\end{lemma}

We first deduce Theorem~\ref{thm: coloring} from Lemma~\ref{lemma: degeneracy reduction} and Theorem~\ref{thm: random greedy}, and then prove Lemma~\ref{lemma: degeneracy reduction}.
\begin{proof}[Proof of Theorem~\ref{thm: coloring}]
Fix $k\ge2$, and set
\[
C\coloneqq\max\left\{\frac{396}{1-(3/5)^{\frac{1}{k-1}}},\,9e^8\right\}.
\]
Fix $n\in\N$.
We show by induction on $d$ that, for every $d\in\N$, the bound in Theorem~\ref{thm: coloring} holds for every $k$-uniform $d$-degenerate triangle-free hypergraph on at most $n$ vertices; this suffices, since the right-hand side of the bound is nondecreasing in $n$.
Let $d\in\N$ and suppose that the induction hypothesis holds for every smaller value of $d$.

Let $\cH$ be a $k$-uniform $d$-degenerate triangle-free hypergraph on at most $n$ vertices. Let $x\coloneqq d^{\frac{1}{k-1}}/\log(2n)$, and we would like to prove assuming the induction hypothesis that
\[
\chi(\cH)\le C\left(\frac{d}{\log(e+x)}\right)^{\frac{1}{k-1}}+C\log(2n).
\]

We first consider the case $d^{\frac{1}{k-1}}<4e^6\log(2n)$. In this case, we apply Theorem~\ref{thm: random greedy} to $\cH$ and obtain
\[
\chi(\cH)\le \max\left\{\left\lceil2e^{\frac{2}{k-1}}d^{\frac{1}{k-1}}\right\rceil,\,\left\lceil2\log n\right\rceil\right\} \le 8e^8\log(2n)+1\le 9e^8\log(2n)\le C\log (2n),
\]
where we used $d^{\frac{1}{k-1}}<4e^6\log(2n)$ and $e^8\log 2\ge1$. This proves the desired upper bound.

Let us now consider the case $d^{\frac{1}{k-1}}\ge4e^6\log(2n)$.
Then $d\ge(4e^6\log 2)^{k-1}\ge3$, so $d'\coloneqq\lfloor d/2\rfloor$ satisfies $1\le d'<d$ and $d/3\le d'\le d/2$. In this case, we apply Lemma~\ref{lemma: degeneracy reduction}, obtaining pairwise disjoint independent sets $I_1,\dots,I_\ell$ of $\cH$ such that $\cH'\coloneqq\cH[V(\cH)\setminus(I_1\cup\dots\cup I_\ell)]$ is $d'$-degenerate and
\[
\ell\le396\left(\frac{d}{\log(e+x)}\right)^{\frac{1}{k-1}}.
\]
Since $\cH'$ is an induced subhypergraph of $\cH$, every independent set of $\cH'$ is an independent set of $\cH$.
Hence a proper coloring of $\cH'$ with $\chi(\cH')$ colors, together with a new color for each $I_j$, is a proper coloring of $\cH$, and so
\begin{equation}\label{eq: total colors}
\chi(\cH)\le\ell+\chi(\cH').
\end{equation}
As $\cH'$ is triangle-free and has at most $n$ vertices, we may use the induction hypothesis to bound $\chi(\cH')$.
Let $x'\coloneqq d'^{\frac{1}{k-1}}/\log(2n)$. We then have
\[
\chi(\cH')\le C\left(\frac{d'}{\log(e+x')}\right)^{\frac{1}{k-1}}+C\log(2n).
\]
Combining this with~\eqref{eq: total colors} and the bound on $\ell$, we obtain
\[\chi(\cH)\le 396\left(\frac{d}{\log(e+x)}\right)^{\frac{1}{k-1}}+C\left(\frac{d'}{\log(e+x')}\right)^{\frac{1}{k-1}}+C\log(2n).\]
Using that $d'\ge d/3$ gives $x'\ge3^{-\frac{1}{k-1}}x\ge x/3>e^6$ and hence $\log(e+x')\ge6$ and $\log(e+x)\le\log(3(e+x'))=\log(e+x')+\log3$, and so, using $d'\le d/2$,
\[
\frac{d'/\log(e+x')}{d/\log(e+x)}\le\frac{1}{2}\left(1+\frac{\log3}{6}\right)\le\frac{3}{5}.
\]
Consequently, we obtain
\begin{align*}
    \chi(\cH)&\le(396+(3/5)^{\frac{1}{k-1}} C)\left(\frac{d}{\log(e+x)}\right)^{\frac{1}{k-1}}+C\log(2n)\\ &\le C\left(\frac{d}{\log(e+x)}\right)^{\frac{1}{k-1}}+C\log(2n),
\end{align*}
where the last inequality uses $C\ge\frac{396}{1-(3/5)^{\frac{1}{k-1}}}$. This completes the proof.
\end{proof}
\subsection{Proof of Lemma~\ref{lemma: degeneracy reduction}} We first outline the proof of Lemma~\ref{lemma: degeneracy reduction} and prove an auxiliary result (Fact~\ref{prop: representatives}), which we will use in the proof.

Let $\cH$ be a $d$-degenerate $k$-uniform triangle-free hypergraph on at most $n$ vertices and fix a $d$-degenerate ordering of $V(\cH)$. We will find the independent sets $I_1,\dots, I_\ell$ promised in the statement of Lemma~\ref{lemma: degeneracy reduction} in $\ell$ rounds, in each of which we will apply Algorithm~\ref{algorithm: iset triangle-free}.

To be more precise, we will find $I_1$ by applying Algorithm~\ref{algorithm: iset triangle-free} to $\cH$. We will then condition on the output $I_1$ and consider the subhypergraph of $\cH$ induced by the (random) set $V_2\coloneqq V(\cH)\setminus I_1$. Continuing in this way for $j=2,\dots, \ell$, we will assume that we have a vertex set $V_j$ at the $j$-th step and the hypergraph $\cH[V_j]$. Running Algorithm~\ref{algorithm: iset triangle-free} on $\cH[V_j]$ produces an independent set $I_{j}$ and we will set $V_{j+1}\coloneqq V_{j}\setminus I_j$.

The main goal of the rest of this section is to analyze this random process and show that, with positive probability, the final hypergraph $\cH[V_{\ell+1}]$ is $\lfloor d/2\rfloor$-degenerate. To this end, for $v=v_i$, recall that $\cH_i= \cH[\{v_1,\dots, v_i\}]$ and consider the family of $(k-1)$-sets
\[\cA_v\coloneqq \{e\setminus \{v\}\,:\,e\in E(\cH_i) \text{ and } v\in e\}.\]
We say that a set $A\in \cA_v$ is \emph{destroyed} in a round if any one of its vertices is selected in that round, that is, lies in the independent set sampled in that round. For each $v\in V(\cH)$ and $j\in \{1,\dots, \ell+1\}$, let the number of sets in $\cA_v$ that remain in round $j$ be denoted by
\[Y_j(v)\coloneqq |\{A\in \cA_v\,:\,A\subseteq V_j\}|.\]
The number of sets of $\cA_v$ destroyed in round $j$ is $Y_j(v)-Y_{j+1}(v)$, so it would be natural to show directly that this quantity is large in each round. For $k=2$, the sets in $\cA_v$ are single vertices, so each selected vertex destroys at most one of them, and a Chernoff-type bound applies. For $k\ge3$, however, a single selected vertex may lie in many sets of $\cA_v$, so $Y_j(v)-Y_{j+1}(v)$ may have a heavy upper tail, which makes such a bound unavailable.

To simplify the analysis of the number of sets destroyed in a round, we assign each $A\in \cA_v$ a representative vertex $r(A)\in A$ so that no vertex represents too many sets (Fact~\ref{prop: representatives} below shows that such an assignment is possible). We then only count the sets destroyed through their representative being selected in an independent set $I_j$. Let the number of $A\in \cA_v$ destroyed in round $j$ due to $r(A)$ being selected be denoted by
\[X_j(v)\coloneqq |\{A\in \cA_v\,:\,A\subseteq V_j \text{ and } r(A)\in I_j \}|.\]
We show that, in every round in which many sets of $\cA_v$ remain, $X_j(v)$ is large in expectation, and then use a concentration argument over the $\ell$ rounds to show that enough sets are destroyed. This step presents some additional technical challenges, which we discuss later (before the proof of Claim~\ref{lemma: one round}). Finally, this allows us to show that
\[
\pr\left(Y_{\ell+1}(v)>\frac{d}{2}\right)\le\frac{1}{2n}.
\]
A union bound over all $v\in V(\cH)$ then completes the proof. We now proceed to the details.

\begin{bfact}\label{prop: representatives}
Let $k\ge2$ be an integer, let $d\in\N$, and let $\cA$ be a family of at most $d$ distinct $(k-1)$-element sets.
There exists a family of representatives $\{r(A)\in A\,:\,A\in \cA\}$ so that every element of $\bigcup_{A\in\cA}A$ represents at most $\left\lceil d^{\frac{k-2}{k-1}}\right\rceil$ members of $\cA$.
\end{bfact}

\begin{proof}
Let $b\coloneqq\left\lceil d^{\frac{k-2}{k-1}}\right\rceil$.
Consider the bipartite graph $G$ with vertex parts $\cA$ and
$U=\bigcup_{A\in\cA}A$, where $A\in\cA$ is adjacent to
$x\in U$ if $x\in A$. For every nonempty subfamily $\cB\subseteq\cA$, we have
\[
|N_G(\cB)|^{k-1}\ge {|N_G(\cB)| \choose k-1} \ge |\cB|
\]
and since $|\cB|\le |\cA|\le d$,
\[
b|N_G(\cB)| \ge b |\cB|^{\frac{1}{k-1}} \ge |\cB|.
\]
Let $G_b$ be the bipartite graph obtained from $G$ by replacing each vertex $x\in U$ with $b$ copies, each adjacent to the same members of $\cA$ as $x$. For every nonempty $\cB\subseteq\cA$, the neighborhood of $\cB$ in $G_b$ has size $b|N_G(\cB)|\ge|\cB|$, so, by Hall's theorem, $G_b$ has a matching that covers $\cA$. For each $A\in\cA$, let $r(A)$ be the vertex of $U$ whose copy is matched to $A$. Then $r(A)\in A$, and each $x\in U$ represents at most $b$ members of $\cA$, as desired.
\end{proof}

Before we prove Lemma~\ref{lemma: degeneracy reduction}, we set up the parameters that will be used to apply Proposition~\ref{prop: weaker fractional for ordinary coloring} and in Fact~\ref{lemma: parameter properties} below we record the relationship between the parameters that we will subsequently need.

For the rest of this subsection, let $k$, $d$, $n$, and $\cH$ be as in Lemma~\ref{lemma: degeneracy reduction}.
Let $m\le n$ be the number of vertices of $\cH$, write $V\coloneqq V(\cH)$, and fix a $d$-degenerate ordering $(v_1,\dots,v_m)$ of $V$; recall that $\cH_i=\cH[\{v_1,\dots,v_i\}]$.

Preparing for applications of Proposition~\ref{prop: weaker fractional for ordinary coloring}, we set
\begin{align}
    \label{eq: betaalphal}
    \beta\coloneqq\log\left(\frac{d^{\frac{1}{k-1}}}{4\log(2n)}\right),
\qquad
\alpha\coloneqq\left(\frac{\beta}{6d}\right)^{\frac{1}{k-1}},\qquad\text{ and } \qquad
 \ell\coloneqq\lceil32/\alpha\rceil.
\end{align}

Note that the hypothesis of Lemma~\ref{lemma: degeneracy reduction} gives $\beta\ge6$.
We also set
\begin{equation}\label{eq: reduction parameters}
\hat{p}\coloneqq\frac{1}{4\log(2n)},
\qquad
b\coloneqq\left\lceil d^{\frac{k-2}{k-1}}\right\rceil,
\qquad
\tau\coloneqq4d\hat{p},
\qquad\text{and}\qquad
\mu\coloneqq\frac{\alpha d}{8}.
\end{equation}
The definitions give $\hat{p}d^{\frac{1}{k-1}}=e^{\beta}$ and $\alpha d^{\frac{1}{k-1}}=(\beta/6)^{\frac{1}{k-1}}\ge1$. We now record the following relationship between these parameters for the subsequent applications of Proposition~\ref{prop: weaker fractional for ordinary coloring}.
\begin{bfact}\label{lemma: parameter properties}
The parameters $\alpha$, $\hat{p}$, $b$, $\tau$, $\mu$, and $\ell$ satisfy the following:
\begin{enumerate}[label=\textup{(P\arabic*)}]
\item\label{item: P order} $0<\alpha<\hat{p}<1/2$ and $\mu<\tau$;
\item\label{item: P sampler} $(1+\hat{p})\,d\alpha^{k-1}\le\frac{1}{2}\log(\hat{p}/\alpha)$;
\item\label{item: P tail} $(\tau+b)\exp\left(-(5-e)\,d\hat{p}/b\right)\le\alpha d/8$; and
\item\label{item: P rounds}  The integer $\ell$ satisfies~\eqref{eq: number of rounds} and $\ell\alpha\ge32$.
\end{enumerate}
\end{bfact}

\begin{proof}
For~\ref{item: P order}, note that $\hat{p}\le1/(4\log2)<1/2$, and that $\beta\ge6$ gives
\[
\frac{\alpha}{\hat{p}}=\left(\frac{\beta}{6}\right)^{\frac{1}{k-1}}e^{-\beta}\le\frac{\beta}{6}\,e^{-\beta}<1.
\]
Thus $\alpha<\hat{p}$, which also implies $\mu<\tau$.

\noindent
For~\ref{item: P sampler}, the left-hand side equals $(1+\hat{p})\beta/6\le\beta/4$, as $\hat{p}<1/2$, while $0\le\log(\beta/6)\le\beta/6$ gives
\[
\log\left(\frac{\hat{p}}{\alpha}\right)=\beta-\frac{1}{k-1}\log\left(\frac{\beta}{6}\right)\ge\beta-\frac{\beta}{6}\ge\frac{\beta}{2}.
\]
For~\ref{item: P tail}, the bound $d^{\frac{k-2}{k-1}}\ge1$ gives $b\le2d^{\frac{k-2}{k-1}}$, and so $d\hat{p}/b\ge e^{\beta}/2\ge1$.
Hence $\tau+b\le5d\hat{p}$ and $(5-e)\,d\hat{p}/b\ge e^{\beta}$, and therefore
\begin{align*}
(\tau+b)\exp\left(-\frac{(5-e)\,d\hat{p}}{b}\right)
&\le5d\hat{p}\exp\left(-e^{\beta}\right)\\
&=5d^{\frac{k-2}{k-1}}e^{\beta}\exp\left(-e^{\beta}\right)\le\frac{d^{\frac{k-2}{k-1}}}{8}\le\frac{\alpha d}{8},
\end{align*}
where the second inequality uses $ze^{-z}\le8e^{-8}<1/40$ for $z=e^{\beta}\ge8$, and the last uses $\alpha d^{\frac{1}{k-1}}\ge1$.

\noindent
Finally, we show~\ref{item: P rounds}. We have $\beta<\frac{\log d}{k-1}<6d$, and so $\alpha<1$ and $\ell\le33/\alpha$.
Moreover, $d^{\frac{1}{k-1}}/\log(2n)=4e^{\beta}$ and $\beta\ge6>\log8$, and so
\[
\log\left(e+\frac{d^{\frac{1}{k-1}}}{\log(2n)}\right)=\log\left(e+4e^{\beta}\right)\le\log\left(8e^{\beta}\right)\le2\beta.
\]
Hence
\[
\ell\le\frac{33}{\alpha}=33\left(\frac{6d}{\beta}\right)^{\frac{1}{k-1}}\le33\cdot12^{\frac{1}{k-1}}\left(\frac{d}{\log\left(e+d^{\frac{1}{k-1}}/\log(2n)\right)}\right)^{\frac{1}{k-1}},
\]
which gives~\eqref{eq: number of rounds}, as $33\cdot12^{\frac{1}{k-1}}\le396$. The second part of~\ref{item: P rounds} follows from $\ell=\lceil32/\alpha\rceil$.
\end{proof}

\begin{proof}[Proof of Lemma~\ref{lemma: degeneracy reduction}]\stepcounter{ForClaims}
\renewcommand{\theForClaims}{\ref*{lemma: degeneracy reduction}}
Recall that $k$, $d$, $n$, $\cH$, $m$, and the ordering $(v_1,\dots,v_m)$ are as above, and let $\hat{p},\alpha, \ell, \tau$, and $\mu$ be as given in~\eqref{eq: betaalphal} and~\eqref{eq: reduction parameters}.

We run the following random process. Set $V_1\coloneqq V$.
For $j=1,\dots,\ell$, run Algorithm~\ref{algorithm: iset triangle-free} on $\cH[V_j]$ with the ordering inherited from the degeneracy ordering $(v_1,\dots,v_m)$, using the parameters $\alpha$ and $\hat{p}$ as defined in~\eqref{eq: betaalphal} and~\eqref{eq: reduction parameters} respectively.

Let $I_j$ be its output, and set $V_{j+1}\coloneqq V_j\setminus I_j$.
Each $I_j$ is an independent set of $\cH[V_j]$, and hence of $\cH$, and the sets $I_1,\dots,I_\ell$ are pairwise disjoint.
Let $\cG_j$ denote the history of rounds $1,\dots,j$. The set $V_j$ is determined by $\cG_{j-1}$. For convenience of notation, we will sometimes condition on $\cG_0$, which is equivalent to not conditioning on any event at all.

Let $v\in V$ and apply Fact~\ref{prop: representatives} with $\cA=\cA_v$ to obtain representatives $r(A)\in A$ for each $A\in\cA_v$ so that every vertex $u\in \bigcup_{A\in\cA_v}A$ represents at most $b=\lceil d^{\frac{k-2}{k-1}}\rceil$ members of $\cA_v$.
For $j\in[\ell+1]$, let $Y_j(v)$ be the number of members of $\cA_v$ contained in $V_j$, and for $j\in[\ell]$, let $X_j(v)$ be the number of those whose representative lies in $I_j$, that is,
\[
Y_j(v)\coloneqq\left|\{A\in\cA_v\,:\,A\subseteq V_j\}\right|
\qquad\text{and}\qquad
X_j(v)\coloneqq\left|\{A\in\cA_v\,:\,A\subseteq V_j\text{ and }r(A)\in I_j\}\right|.
\]
To show that enough sets of $\cA_v$ are destroyed over all $\ell$ rounds, we will apply a Chernoff-type bound to the counts $X_1(v),\dots,X_\ell(v)$ (Claim~\ref{claim: chernoff}). A Chernoff-type bound for $\ell$ random variables with values in $[0,M]$, each with conditional expectation at least $\mu$, gives a failure probability of the form $\exp(-\Omega(\ell\mu/M))$. As $X_j(v)$ may be as large as $d$, taking $M=d$ gives only $\exp(-\Omega(\ell\alpha))$, which is a constant for our choice of $\ell$, whereas a union bound over all vertices requires a failure probability of at most $\frac{1}{2n}$. Truncating at $\tau=4d\hp=d/\log(2n)$ gains the necessary factor of $\log(2n)$ in the exponent. We therefore work with the truncated counts $X_j(v)\I\left\{X_j(v)\le\tau\right\}$. The next claim shows that, in every round in which more than $d/2$ sets of $\cA_v$ remain, the truncated count still has conditional expectation at least $\mu$. Its proof combines a lower bound on $\E[X_j(v)\mid\cG_{j-1}]$ with an upper bound on $\E\left[X_j(v)\I\left\{X_j(v)>\tau\right\}\mid\cG_{j-1}\right]$. These follow from the bounds on the selection probabilities guaranteed by Proposition~\ref{prop: weaker fractional for ordinary coloring}.
\begin{claim}\label{lemma: one round}
For every $v\in V$ and $j\in[\ell]$, if $Y_j(v)>d/2$, we have
\[\E\left[X_j(v)\I\left\{X_j(v)\le\tau\right\}\mid\cG_{j-1}\right]\ge\mu.\]
\end{claim}
\begin{claimproof}
Fix $v\in V$ and $j\in[\ell]$ and an outcome of the first $j-1$ rounds; it suffices to prove the bound conditional on this outcome. Throughout, we write $X_j= X_j(v)$ and $Y_j = Y_j(v)$. Then $V_j$ and $Y_j$ are fixed, and round $j$ is a run of Algorithm~\ref{algorithm: iset triangle-free} on $\cH[V_j]$.

We list the elements of $V_j$ as $(u_1,\dots,u_s)$ in the inherited order, and let $\cF_t$ denote the history of round $j$ through the end of its $t$-th iteration. We apply Proposition~\ref{prop: weaker fractional for ordinary coloring} to the triangle-free hypergraph $\cH[V_j]$ and note that $(u_1,\dots,u_s)$ is a $d$-degenerate ordering of $\cH[V_j]$.
By Fact~\ref{lemma: parameter properties}\ref{item: P order} and~\ref{item: P sampler}, and Proposition~\ref{prop: weaker fractional for ordinary coloring}, for every $t\in[s]$,
\begin{equation}\label{eq: sampler}
\pr(u_t\in I_j\mid\cG_{j-1})\ge\frac{\alpha}{2}
\qquad\text{and}\qquad
\pr(u_t\in I_j\mid\cF_{t-1})\le\hat{p}.
\end{equation}
For each $t\in[s]$, let
\[w(u_{t})\coloneqq |\{A\in \cA_v\,:\,A\subseteq V_j \text{ and } r(A)=u_t\}|.\]
In view of Fact~\ref{prop: representatives}, $0\le w(u_{t})\le b$, and moreover, since $r(A)\in A$ for every $A\in\cA_v$, we have
\[
\sum_{t=1}^{s}w(u_{t})=Y_j\le d,
\qquad\text{and}\qquad
X_j=\sum_{t=1}^{s}w(u_{t})\,\I\left\{u_{t}\in I_j\right\}.
\]
It follows that
\begin{equation}\label{eq: one round mean}
\E[X_j\mid\cG_{j-1}]=\sum_{t=1}^{s}w(u_{t})\,\pr(u_{t}\in I_j\mid\cG_{j-1})
\overset{\eqref{eq: sampler}}{\ge}\frac{\alpha}{2}\sum_{t=1}^{s}w(u_{t})=\frac{\alpha}{2}\,Y_j.
\end{equation}
We now consider the upper tail. To this end, for $0\le t\le s$, let
\[
M_{t}\coloneqq\exp\left(\frac{1}{b}\sum_{h=1}^{t}w(u_h)\,\I\left\{u_h\in I_j\right\}\right).
\]
Then $M_0=1$ and $M_s=e^{X_j/b}$, and $M_{t}$ is determined by $\cF_{t}$, since each $u_h$ can join $I_j$ only during the $h$-th iteration. Note that for every $t\in[s]$,
\[M_t = M_{t-1} \cdot \exp\left(\frac1b w(u_t)\I\{u_t\in I_j\}\right).\] Consequently, we obtain that for every $t\in[s]$,
\begin{align*}
\E[M_{t}\mid\cF_{t-1}]
&=M_{t-1}\left(1-\pr(u_{t}\in I_j\mid\cF_{t-1})+e^{w(u_{t})/b}\,\pr(u_{t}\in I_j\mid\cF_{t-1})\right)\\
&= M_{t-1}\left(1+\left(e^{w(u_{t})/b}-1\right)\pr(u_{t}\in I_j\mid\cF_{t-1})\right)\\
&\overset{\eqref{eq: sampler}}{\le}
M_{t-1}\left(1+\left(e^{w(u_{t})/b}-1\right)\hat{p}\right).
\end{align*}
We simplify the above expression further using that $0\le w(u_{t})/b\le1$ and $e^x - 1\le (e-1)x$ for $x\in [0,1]$, and finally $1+x \le e^x$:
\begin{align*}
\E[M_{t}\mid\cF_{t-1}]\le M_{t-1}\left(1+\frac{(e-1)\,\hat{p}\,w(u_{t})}{b}\right)
\le M_{t-1}\exp\left(\frac{(e-1)\,\hat{p}\,w(u_{t})}{b}\right).
\end{align*}
Recursively applying the above, we get
\[
\E\left[e^{X_j/b}\mid\cG_{j-1}\right]
\le\exp\left(\frac{(e-1)\,\hat{p}}{b}\sum_{t=1}^{s}w(u_{t})\right)
\le\exp\left(\frac{(e-1)\,d\hat{p}}{b}\right).
\]
By Markov's inequality, for every $y\ge0$,
\begin{align}
\label{eq: AzumaZj}
\pr(X_j>y\mid\cG_{j-1})\le e^{-y/b}\,\E\left[e^{X_j/b}\mid\cG_{j-1}\right]\le\exp\left(-\frac{y-(e-1)\,d\hat{p}}{b}\right).
\end{align}
The random variable $\tilde{X}_j \coloneqq X_j\I\left\{X_j>\tau\right\}$ is nonnegative, and for every $y\ge0$, we have $\tilde{X}_j>y$ if and only if $X_j>\max\{y,\tau\}$.
Splitting the integral below at $\tau$, and using that $\max\{y,\tau\}=\tau$ for $y\le\tau$ and $\max\{y,\tau\}=y$ for $y\ge\tau$, we obtain
\begin{align}
\E\left[\tilde{X}_j\mid\cG_{j-1}\right]
&=\int_0^{\infty}\pr\left(\tilde{X}_j >y\mid\cG_{j-1}\right)dy = \int_0^{\infty}\pr(X_j>\max\{y,\tau\}\mid\cG_{j-1})\,dy\\
&=\tau\,\pr(X_j>\tau\mid\cG_{j-1})+\int_{\tau}^{\infty}\pr(X_j>y\mid\cG_{j-1})\,dy\\
&\overset{\eqref{eq: AzumaZj}}{\le}(\tau+b)\exp\left(-\frac{\tau-(e-1)\,d\hat{p}}{b}\right)\\
&\overset{\eqref{eq: reduction parameters}}{=}(\tau+b)\exp\left(-\frac{(5-e)\,d\hat{p}}{b}\right)
\overset{\ref{item: P tail}}{\le}\frac{\alpha d}{8}.\label{eq: one round tail}
\end{align}
Finally, suppose that $Y_j>d/2$.
Combining~\eqref{eq: one round mean} and~\eqref{eq: one round tail} gives
\[
\E\left[X_j\I\left\{X_j\le\tau\right\}\mid\cG_{j-1}\right]
=\E[X_j\mid\cG_{j-1}]-\E\left[X_j\I\left\{X_j>\tau\right\}\mid\cG_{j-1}\right]
\ge\frac{\alpha Y_j}{2}-\frac{\alpha d}{8} \ge \frac{\alpha d}{4}-\frac{\alpha d}{8} = \mu,
\]
as claimed.
\end{claimproof}

We now define the random variables to which we apply the Chernoff-type bound. As explained before Claim~\ref{lemma: one round}, we truncate $X_j$ at $\tau$. Moreover, Claim~\ref{lemma: one round} bounds the conditional expectation of the truncated count only in rounds with $Y_j>d/2$. Once $Y_j\le d/2$, however, the desired bound for $v$ already holds, as $Y_{\ell+1}\le Y_j$, and so from that round on we may replace $X_j$ by the constant $\mu=\alpha d/8$. Formally, for $j\in[\ell]$, let
\[
Z_j\coloneqq
\begin{cases}
X_j\I\left\{X_j\le\tau\right\} & \text{if }Y_j>d/2,\\
\mu & \text{if }Y_j\le d/2.
\end{cases}
\]
If more than $d/2$ sets of $\cA_v$ remain at the end, that is, $Y_{\ell+1}>d/2$, then, since $V_{j+1}\subseteq V_j$ and hence $Y_1\ge Y_2\ge\dots\ge Y_{\ell+1}$, we must have had $Y_j>d/2$ for every $j\in[\ell]$. Indeed, this implies that $Z_{j}\le X_j$ through all these rounds. Since at least $X_j$ sets of $\cA_v$ are destroyed in the $j$-th round (each set counted by $X_j$ is contained in $V_j$ but not in $V_{j+1}$), we have $X_j\le Y_j-Y_{j+1}$, and as $Y_1=|\cA_v|\le d$,
\[
\sum_{j=1}^{\ell}Z_j \le \sum_{j=1}^{\ell}X_j\le Y_1-Y_{\ell+1}< d/2.
\]
Since $\ell\alpha\ge32$ and $\mu=\alpha d/8$, we have $\ell\mu/4\ge d>d/2$, and therefore
\begin{align}
\label{eq: p(yl)ub}
    \pr(Y_{\ell+1}>d/2) \le \pr\left(\sum_{j=1}^{\ell}Z_j\le\frac{\ell\mu}{4}\right).
\end{align}
We bound the term on the right in the following claim.
\begin{claim}\label{claim: chernoff}
\[\pr\left(\sum_{j=1}^{\ell}Z_j\le\frac{\ell\mu}{4}\right)\le\frac{1}{2n}\]
\end{claim}

\begin{claimproof}
Note that the random variable $Z_j$ is determined by $\cG_j$, since $Y_j$ is determined by $\cG_{j-1}$ and $X_j$ is determined by $\cG_j$. Claim~\ref{lemma: one round} ensures that $\E[Z_j\mid\cG_{j-1}]\ge\mu$, and since $\mu < \tau$ by Fact~\ref{lemma: parameter properties}\ref{item: P order}, we have $0\le Z_j \le \tau$. By convexity, $4^{-x}\le1-\frac{3}{4}\,x$ for $x\in[0,1]$. Using this with $x=Z_j/\tau$ we obtain that for every $j\in[\ell]$,
\[
\E\left[4^{-Z_j/\tau}\mid\cG_{j-1}\right]\le1-\frac{3\mu}{4\tau}\le\exp\left(-\frac{3\mu}{4\tau}\right).
\]
Let $S\coloneqq\sum_{j=1}^{\ell}Z_j$. As each $Z_j$ is determined by $\cG_j$, applying the above bound for $j=\ell,\ell-1,\dots,1$ and using the tower property of conditional expectation, we obtain $\E\left[4^{-S/\tau}\right]\le\exp\left(-\frac{3\ell\mu}{4\tau}\right)$.
By Markov's inequality,
\begin{align*}
\pr\left(S\le\frac{\ell\mu}{4}\right)
&=\pr\left(4^{-S/\tau}\ge4^{-\frac{\ell\mu}{4\tau}}\right)
\le4^{\frac{\ell\mu}{4\tau}}\exp\left(-\frac{3\ell\mu}{4\tau}\right)\\
&=\exp\left((\log4-3)\,\frac{\ell\mu}{4\tau}\right)
\le\exp\left(-\frac{\ell\mu}{4\tau}\right).
\end{align*}
By~\eqref{eq: reduction parameters}, we have $\mu/\tau=\alpha/(32\hat{p})=\alpha\log(2n)/8$, and so
\[
\exp\left(-\frac{\ell\mu}{4\tau}\right)\le \exp\left(-\frac{\ell\alpha\log(2n)}{32}\right)\overset{\ref{item: P rounds}}{\le}\frac{1}{2n},
\]
as desired.
\end{claimproof}

\noindent
By~\eqref{eq: p(yl)ub} and Claim~\ref{claim: chernoff} we have
\[
\pr(Y_{\ell+1}>d/2)\le\frac{1}{2n}.
\]
A union bound over the $m\le n$ choices of $i\in[m]$ shows that, with probability at least $1/2$, the bound $Y_{\ell+1}\le d/2$ holds for $v=v_i$ simultaneously for all $i\in[m]$.
In this case, for each $v_i\in V_{\ell+1}$, at most $\lfloor d/2\rfloor$ edges of $\cH[V_{\ell+1}]$ contain $v_i$ and are contained in $\{v_1,\dots,v_i\}$, and so the ordering inherited from $(v_1,\dots,v_m)$ is a $\lfloor d/2\rfloor$-degenerate ordering of $\cH[V_{\ell+1}]$, completing the proof of Lemma~\ref{lemma: degeneracy reduction}.
\end{proof}

\section{Concluding remarks}\label{section: concluding remarks}

In this paper, we introduced a randomized algorithm for sampling independent sets in triangle-free $k$-uniform hypergraphs, and showed that analyzing the entropy of its output yields both an asymptotically sharp lower bound on the number of independent sets (Theorem~\ref{theo: counting}) and a bound on the fractional chromatic number in terms of the degeneracy (Theorem~\ref{thm: degenerate}). We conclude with two open problems, followed by a remark on hypergraphs with few triangles.

\subsubsection*{Optimal constant for fractional coloring.}
Theorem~\ref{thm: degenerate} confirms a conjecture from~\cite{dhawan2026fractional}, but its leading constant does not match the best known lower bound. Dhawan, Li, Methuku, Vo, and Yuan~\cite[Theorem~1.5(ii)]{uncrowded} showed that, for every $\eps>0$ and all integers $k,g\ge2$, if $d$ is sufficiently large and $n$ is sufficiently large in terms of $d$, then there exists an $n$-vertex $k$-uniform $d$-degenerate hypergraph $\cH$ of girth at least $g$ satisfying
\begin{equation}
\label{eqn: uncrowdedlb}
    \chi_f(\cH) \ge \left(1-\eps\right)\left((k-1) \, \frac{d}{\log d}\right)^{\frac{1}{k-1}}.
\end{equation}
Taking $g\ge4$ shows that~\eqref{eqn: uncrowdedlb} also holds for triangle-free hypergraphs. The ratio between the bound in Theorem~\ref{thm: degenerate} and~\eqref{eqn: uncrowdedlb} is $k^{k/(k-1)}/(k-1)$, which equals $4$ for $k=2$. For uncrowded hypergraphs, the same sampling algorithm attains the optimal constant, and the analysis of Dhawan, Li, Methuku, Vo, and Yuan~\cite{uncrowded} relies on a second-moment argument. In the triangle-free setting, however, a vertex may lie in many $4$-cycles, and, at least for $k=2$, the gap cannot be closed by a sharper analysis alone.
Indeed, for triangle-free graphs, Allen, Dhawan, and Noel~\cite[Section~4]{high_girth} describe a construction in which, when a certain vertex is processed, its weight has either been set to $0$ or exceeds the threshold $\hp$, so that the algorithm cannot achieve a better constant. This construction does not directly extend to hypergraphs, but since the case $k=2$ should be the easiest, we expect the same limitation for every $k\ge3$. Improving the constant for triangle-free hypergraphs is therefore likely to require modifying the algorithm, and not only its analysis.
Since the upper bound~\eqref{eq: uncrowdedub} matches~\eqref{eqn: uncrowdedlb} for uncrowded hypergraphs, it is natural to ask whether the same holds under the weaker assumption of triangle-freeness.

\begin{question}\label{question: optimal fractional}
    Let $k \ge 2$ be an integer. Does every $k$-uniform $d$-degenerate triangle-free hypergraph $\cH$ satisfy
    \[
        \chi_f(\cH) \le (1+o_d(1))\left((k-1)\,\frac{d}{\log d}\right)^{\frac{1}{k-1}}?
    \]
\end{question}

For $k = 2$, this is precisely the conjecture of Martinsson and Steiner~\cite[Conjecture~5.2]{martinsson2025random}, which remains open in general; Allen, Dhawan, and Noel~\cite{high_girth} recently proved it for graphs of girth at least \(5\). Interestingly, the constant $(k-1)^{\frac{1}{k-1}}$ coincides with the well-studied \emph{shattering threshold} for independent sets and colorings of sparse random hypergraphs~\cite{Achlioptas, Zdeborova, ayre2019hypergraph, ayre2019rigid}, and with the constant predicted by the \emph{coupon-collector heuristic} for coloring hypergraphs of large girth and bounded maximum degree~\cite{DMV26coloring, yu2026list}.

\subsubsection*{Second-order terms in $i(\cH)$.}
Theorems~\ref{theo: counting} and~\ref{thm: counting upper statement} (in Appendix~\ref{appendix}) determine the minimum number of independent sets in $k$-uniform triangle-free hypergraphs of average degree $d$ only up to a multiplicative factor of $1+O(\log\log d/\log d)$ in the exponent. Indeed, after factoring out $n\bigl(\frac{1}{k-1}\frac{\log d}{d}\bigr)^{\frac{1}{k-1}}$, the second-order term is $-\frac{k}{k-1}\log\log d$ in our lower bound and $-\frac{1}{k-1}\log\log d$ in the upper bound. For $k=2$, the upper bound is the truth: Buys, van den Heuvel, and Kang~\cite{buys2025triangle} determined the infimum of $\log i(G)/|V(G)|$ over triangle-free graphs $G$ of average degree at most $d$ up to an additive $O(1/d)$ term, and their lower bound matches the second-order term $-\frac{n}{d}\log d\log\log d$ of Theorem~\ref{thm: counting upper statement}. In contrast, Theorem~\ref{theo: counting} has second-order term $-\frac{2n}{d}\log d\log\log d$ for $k=2$, and optimizing the parameters in our argument does not improve it. We conjecture that the upper bound reflects the truth for every $k$.

\begin{conjecture}\label{conj: second order}
    Let $k\ge2$ be an integer. There exists $D_k>0$ such that, for every sufficiently large $d$ and every $n\in\N$, every $n$-vertex $k$-uniform triangle-free hypergraph $\cH$ with average degree at most $d$ satisfies
    \[
        \log i(\cH)\ge n\left(\frac{1}{k-1}\frac{\log d}{d}\right)^{\frac{1}{k-1}}\left(\frac{\log d}{k}-\frac{\log\log d}{k-1}-D_k\right).
    \]
\end{conjecture}

\subsubsection*{Hypergraphs with few triangles.}
We remark that our fractional coloring result extends naturally from triangle-free hypergraphs to \textit{hypergraphs with few triangles}.
Alon, Krivelevich, and Sudakov~\cite{AKSConjecture} initiated this line of work by extending Johansson's bound to graphs with few triangles: if \(G\) has maximum degree \(\Delta\) and every vertex lies in at most \(\Delta^2/f\) triangles, then
$\chi(G) = O(\Delta/\log f).$
This was later generalized to rank-$3$ hypergraphs by Cooper and Mubayi~\cite{cooper2016coloring}, and to arbitrary rank by Li and Postle~\cite{lipostle2022}.

As a straightforward consequence of Theorem~\ref{thm: degenerate}, we obtain a fractional coloring analogue of these results for \(k\)-uniform hypergraphs in terms of degeneracy. We first introduce the necessary notation.
For hypergraphs $\cF,\cH$ and $v\in V(\cF)$, let \(\Delta_{\cF,v}(\cH)\) be the maximum number of copies of \(\cF\) in \(\cH\) in which \(v\) corresponds to \(u\), over all \(u\in V(\cH)\),
and set
\[
\Delta_{\cF}(\cH)
\coloneqq \min_{v\in V(\cF)}\Delta_{\cF,v}(\cH).
\]
Let $\cT$ denote the family of $k$-uniform triangles, and write
$v(T)\coloneqq |V(T)|$ for $T\in\cT$.

\begin{theorem}\label{thm:degenerate-sparse-triangles}
For every integer $k\ge2$, there exist constants $K_k>0$ and $f_0>1$ such that the following holds. Let $d\in\N$ and $f_0\le f\le d$. If $\cH$ is an $n$-vertex $k$-uniform $d$-degenerate hypergraph satisfying
\[
\Delta_T(\cH)\le
d^{\frac{v(T)-1}{k-1}}/f
\qquad\text{for every }T\in\cT,
\]
then
\[
\chi_f(\cH)\le K_k
\left(\frac{d}{\log f}\right)^{\frac{1}{k-1}}.
\]
Moreover, for fixed $k$, there is a $\mathrm{poly}(n,d)$-time algorithm that samples an independent set $I\subseteq V(\cH)$ such that
\[
\pr(v\in I)\ge\frac1{K_k}
\left(\frac{\log f}{d}\right)^{\frac{1}{k-1}}
\qquad\text{for every }v\in V(\cH).
\]
\end{theorem}
The proof uses a standard random sampling and alteration argument to obtain a triangle-free induced subhypergraph, to which we apply Theorem~\ref{thm: degenerate}; we omit the details. As in Theorem~\ref{thm: degenerate}, the assumptions of Theorem~\ref{thm:degenerate-sparse-triangles} can be relaxed to restrict only certain triangle configurations; see Remark~\ref{remark: forbidden configurations}.

\subsection*{Statement of AI use}
All mathematical ideas are due to the authors, who take full responsibility for the content of the paper. GPT Astra and Claude Opus 5.5 were used to polish parts of the text, identify typos, and check the mathematical claims in the paper, as well as to suggest simplifications of some routine computations in the appendix.

\vspace{2mm}
\printbibliography

\appendix

\section{High-girth hypergraphs with few independent sets}\label{appendix}

We use the definitions of cycles and girth from Section~\ref{subsection: background}; in an $\ell$-cycle with edges $e_1,\dots,e_\ell$ and vertices $v_1,\dots,v_\ell$ as in that definition, we call $v_1,\dots,v_\ell$ its \emph{core vertices}. Throughout this appendix, the \emph{average degree} of a $k$-uniform hypergraph $\cH$ is $k|E(\cH)|/|V(\cH)|$.

In this appendix, we show that the bound in Theorem~\ref{theo: counting} is asymptotically tight, even for hypergraphs of arbitrarily large girth, using the following standard random construction.

\begin{theorem}\label{thm: counting upper statement}
    Let $k, g\ge2$ be integers. There exist $C_k, d_0>0$ such that, for every $d\ge d_0$, there exists $n_0$ such that the following holds for every $n\ge n_0$. There is an $n$-vertex $k$-uniform hypergraph $\cH$ of girth at least $g$ and average degree at most $d$ satisfying
    \[
    \log i(\cH)\le n\left(\frac{1}{k-1}\frac{\log d}{d}\right)^{\frac{1}{k-1}}\left(\frac{\log d}{k}-\frac{\log\log d}{k-1}+C_k\right).
    \]
\end{theorem}

Since every hypergraph of girth at least $4$ is triangle-free, Theorems~\ref{theo: counting} and~\ref{thm: counting upper statement} together show that, as $d\to\infty$, the optimal constant $C$ in a bound of the form $\log i(\cH)\ge C\,n\,(\log d)^{\frac{k}{k-1}}/d^{\frac{1}{k-1}}$ over $k$-uniform triangle-free hypergraphs $\cH$ with average degree $d$ is
\[
    \frac{1}{k(k-1)^{\frac{1}{k-1}}} + o_d(1).
\]
Similarly, since every hypergraph of girth at least $3$ is linear, Theorem~\ref{thm: counting upper statement} shows that~\eqref{eq:CDM-counting} cannot hold with any constant $a_k > \frac{1}{k(k-1)^{\frac{1}{k-1}}}$ for all sufficiently large $d$.

The construction is obtained by taking an Erd\H{o}s--R\'enyi random $k$-uniform hypergraph with expected average degree slightly less than $d$, and deleting one vertex of each short cycle from it. We first prove two lemmas. The first is an elementary inequality, which we use to bound the expected number of independent sets of each size.

\begin{lemma}\label{lem: key inequality}
    Let $k\ge2$ be an integer. There exists $A_k>0$ such that, if $d$ is sufficiently large in terms of $k$ and $d-2\le d'\le d$, then, for every $x\in[0,1]$,
    \[
        x\log\frac{e}{x}-\frac{d'}{k}\,x^k\le\left(\frac{1}{k-1}\frac{\log d}{d}\right)^{\frac{1}{k-1}}\left(\frac{\log d}{k}-\frac{\log\log d}{k-1}+A_k\right),
    \]
    with the convention $0\log(e/0)=0$.
\end{lemma}

\begin{proof}
We may assume that $x>0$. Let $x_0\coloneqq\bigl(\frac{1}{k-1}\frac{\log d}{d}\bigr)^{\frac{1}{k-1}}$ be the first factor on the right-hand side. As $t\log(x_0/t)\le x_0/e$ for every $t>0$, we have
\[
    x\log\frac{e}{x}=\left(1+\log\frac{1}{x_0}\right)x+x\log\frac{x_0}{x}\le\left(1+\log\frac{1}{x_0}\right)x+\frac{x_0}{e}.
\]
Recall the weighted AM--GM inequality:
\[\lambda u + (1-\lambda)v \ge u^\lambda v^{1-\lambda}\]
for $\lambda \in (0, 1)$ and $u, v > 0$.
Applying the above with $\lambda = \frac{1}{k}$, $u = d'x^k$, and $v = \bigl(1+\log\frac{1}{x_0}\bigr)^{k/(k-1)}d'^{-1/(k-1)}$, we obtain
\[
    \left(1+\log\frac{1}{x_0}\right)x\le\frac{d'}{k}\,x^k+\frac{k-1}{k}\left(1+\log\frac{1}{x_0}\right)\left(\frac{1+\log(1/x_0)}{d'}\right)^{\frac{1}{k-1}}.
\]
It therefore suffices to show that the last term is at most $x_0\bigl(\frac{\log d}{k}-\frac{\log\log d}{k-1}+O_k(1)\bigr)$. By the definition of $x_0$,
\[
    1+\log\frac{1}{x_0}=\frac{\log d-\log\log d+O_k(1)}{k-1}.
\]
Hence, using $d'\ge d-2$ and Bernoulli's inequality,
\begin{align*}
    \left(\frac{1+\log(1/x_0)}{d'}\right)^{\frac{1}{k-1}} &=x_0\left(\frac{d}{d'}\right)^{\frac{1}{k-1}}\left(1-\frac{\log\log d-O_k(1)}{\log d}\right)^{\frac{1}{k-1}}\\
    &\le x_0\left(1-\frac{\log\log d}{(k-1)\log d}+O_k\left(\frac{1}{\log d}\right)\right).
\end{align*}
Multiplying by $\frac{k-1}{k}\bigl(1+\log\frac{1}{x_0}\bigr)=\frac{1}{k}\bigl(\log d-\log\log d+O_k(1)\bigr)$ and using $(\log\log d)^2=O(\log d)$, we obtain an upper bound of
\[
    x_0\left(\frac{\log d}{k}-\frac{\log\log d}{k}-\frac{\log\log d}{k(k-1)}+O_k(1)\right)=x_0\left(\frac{\log d}{k}-\frac{\log\log d}{k-1}+O_k(1)\right),
\]
as desired.
\end{proof}

For an integer $N\ge k$ and $p\in[0,1]$, let $\cH^{(k)}(N,p)$ denote the random $k$-uniform hypergraph on $N$ vertices in which each $k$-subset is an edge independently with probability $p$.

\begin{lemma}\label{lem: expected independent sets}
Let $k\ge2$ and $N\ge k$ be integers, let $d'>0$, and suppose that $p\coloneqq d'/\binom{N-1}{k-1}\le1$. Then, for every $0\le j\le N$, writing $x\coloneqq j/N$,
\[
    \binom{N}{j}(1-p)^{\binom{j}{k}}\le\exp\left(N\left(x\log\frac{e}{x}-\frac{d'}{k}\,x^k\right)+(k-1)\,d'\right).
\]
\end{lemma}

\begin{proof}
We have $\binom{N}{j}\le(eN/j)^j=\exp\bigl(Nx\log(e/x)\bigr)$ and $(1-p)^{\binom{j}{k}}\le\exp\bigl(-p\binom{j}{k}\bigr)$. It therefore suffices to show that $p\binom{j}{k}\ge\frac{Nd'}{k}x^k-(k-1)d'$. This is trivial if $j<k$, as then the right-hand side is nonpositive. If $j\ge k$, then
\[
    p\binom{j}{k}=\frac{d'j}{k}\prod_{i=1}^{k-1}\frac{j-i}{N-i}\ge\frac{d'N}{k}\,x\left(x-\frac{k}{N}\right)^{k-1}\ge\frac{d'N}{k}\left(x^k-\frac{k(k-1)}{N}\right),
\]
as desired.
\end{proof}

We are now ready to prove Theorem~\ref{thm: counting upper statement}.

\begin{proof}[Proof of Theorem~\ref{thm: counting upper statement}]
\stepcounter{ForClaims}
\renewcommand{\theForClaims}{\ref*{thm: counting upper statement}}
Let $C_k\coloneqq A_k+1$, where $A_k$ is as in Lemma~\ref{lem: key inequality}. Let $d$ be sufficiently large in terms of $k$, set $d'\coloneqq d-2$, and let $R\coloneqq\lceil4c_{k,g}\,d^{g-1}\rceil$, where $c_{k,g}>0$ is a constant depending only on $k$ and $g$, to be chosen in Claim~\ref{claim: short cycles}. Let $n$ be sufficiently large in terms of $k$, $d$, and $g$, and set $N\coloneqq n+R$ and $p\coloneqq d'/\binom{N-1}{k-1}$, so that $p\le1$. Let $\cH\sim\cH^{(k)}(N,p)$. For $2\le\ell<g$, let $X_\ell$ be the number of $\ell$-cycles in $\cH$, counted as sequences $(e_1,\dots,e_\ell;v_1,\dots,v_\ell)$ as in the definition, and let $X\coloneqq\sum_{\ell=2}^{g-1}X_\ell$.

\begin{claim}\label{claim: expected count}
    $\displaystyle\log\E[i(\cH)]\le N\left(\frac{1}{k-1}\frac{\log d}{d}\right)^{\frac{1}{k-1}}\left(\frac{\log d}{k}-\frac{\log\log d}{k-1}+A_k\right)+(k-1)\,d+\log(N+1).$
\end{claim}

\begin{claimproof}
A set of $j$ vertices is independent in $\cH$ if and only if none of its $\binom{j}{k}$ subsets of size $k$ is an edge, so $\E[i(\cH)]=\sum_{j=0}^{N}\binom{N}{j}(1-p)^{\binom{j}{k}}$. The claim follows by applying Lemma~\ref{lem: expected independent sets} and then Lemma~\ref{lem: key inequality} with $x=j/N$ to each of the $N+1$ terms.
\end{claimproof}

\begin{claim}\label{claim: short cycles}
    There exists $c_{k,g}>0$, depending only on $k$ and $g$, such that $\E[X]\le c_{k,g}\,d^{g-1}$.
\end{claim}

\begin{claimproof}
Fix $2\le\ell<g$. There are at most $N^\ell$ choices for the core vertices of an $\ell$-cycle, and, given them, at most $N^{k-2}$ choices for each edge $e_i$, since $e_i$ contains the two core vertices $v_{i-1}$ and $v_i$, where $v_0\coloneqq v_\ell$. As the edges of a cycle are distinct, each such sequence is present in $\cH$ with probability $p^\ell$. As $p=O_k(d/N^{k-1})$, it follows that $\E[X_\ell]\le N^{(k-1)\ell}p^\ell=O_k(d^\ell)$. Summing over $2\le\ell<g$ gives the claim.
\end{claimproof}

\begin{claim}\label{claim: good events}
    With positive probability, $X\le R$, $i(\cH)\le4\,\E[i(\cH)]$, and $|E(\cH)|\le N(d'+1)/k$.
\end{claim}

\begin{claimproof}
By Markov's inequality and Claim~\ref{claim: short cycles}, $\pr(X>R)\le1/4$ and $\pr\bigl(i(\cH)>4\,\E[i(\cH)]\bigr)\le1/4$. Moreover, $|E(\cH)|$ is a binomial random variable with mean $Nd'/k$, so by Chebyshev's inequality,
\[
    \pr\left(|E(\cH)|>\frac{N(d'+1)}{k}\right)\le\frac{Nd'/k}{(N/k)^2}=\frac{kd'}{N}\le\frac{1}{4},
\]
as $N$ is large. A union bound completes the proof.
\end{claimproof}

Fix an outcome $\cH$ satisfying the conclusion of Claim~\ref{claim: good events}. For each cycle of length less than $g$ in $\cH$, choose one vertex of one of its edges, and let $T$ be the set of chosen vertices, so that $|T|\le X\le R$. Choose $V'\subseteq V(\cH)\setminus T$ with $|V'|=n$, which is possible since $N-|T|\ge n$, and let $\cH'\coloneqq\cH[V']$.

We claim that $\cH'$ has the desired properties. Every cycle of length less than $g$ in $\cH$ has an edge containing a vertex of $T$, so $\cH'$ has girth at least $g$. By Claim~\ref{claim: good events}, the average degree of $\cH'$ is at most $k|E(\cH)|/n\le(d'+1)N/n\le d$, as $n$ is large. Finally, as $\cH'$ is an induced subhypergraph of $\cH$, every independent set of $\cH'$ is an independent set of $\cH$, and so, by Claims~\ref{claim: expected count} and~\ref{claim: good events}, $\log i(\cH')\le\log4+\log\E[i(\cH)]$. As $d$ and $n$ are large, replacing $N=n+R$ by $n$ and absorbing the additive terms in Claim~\ref{claim: expected count} increase the constant $A_k$ by at most $1$, which gives the desired bound with $C_k=A_k+1$.
\end{proof}

\end{document}